\documentclass[hidelinks,onefignum,onetabnum]{siamart251216}
\usepackage{xcolor}
\usepackage{float}
\usepackage{booktabs}
\usepackage{enumitem}
\newcommand{\R}{\mathbb{R}}

\DeclareMathOperator{\diver}{div}

\newcommand{\bs}[1]{\boldsymbol{#1}}

\usepackage{tikz}
\usetikzlibrary{positioning,arrows.meta,calc,decorations.pathreplacing}
\definecolor{flowC}{RGB}{28,64,128}
\definecolor{flowN}{RGB}{196,98,16}
\tikzset{
  flowbox/.style={rectangle, rounded corners=3pt, line width=0.6pt,
    align=flush center, font=\small, inner xsep=4pt, inner ysep=3pt},
  coefstep/.style={draw=flowC, fill=flowC!7},
  netstep/.style={draw=flowN, fill=flowN!9},
  datastep/.style={draw=black!55, fill=black!4},
  flowarrow/.style={-{Latex[length=2.2mm,width=1.6mm]}, line width=0.7pt,
    draw=black!70},
  flownote/.style={font=\scriptsize, text=black!75},
}

\usepackage{lipsum}
\usepackage{amsfonts}
\usepackage{graphicx}
\usepackage{epstopdf}
\usepackage{algorithmic}

\usepackage{bm}

\newsiamthm{example}{Example}

\usepackage{amssymb}

\ifpdf
  \DeclareGraphicsExtensions{.eps,.pdf,.png,.jpg}
\else
  \DeclareGraphicsExtensions{.eps}
\fi

\newsiamremark{remark}{Remark}
\newsiamremark{hypothesis}{Hypothesis}
\crefname{hypothesis}{Hypothesis}{Hypotheses}
\newsiamthm{claim}{Claim}
\newsiamremark{fact}{Fact}
\crefname{fact}{Fact}{Facts}

\headers{Tensor-Train Tensor Neural Network Galerkin Method}{Tong Wang, Li-Lian Wang, Sheng Chen, and Tao Tang}

\title{A Tensor-Train Tensor Neural Network (TT-TNN) Galerkin Method for
High-Dimensional Elliptic PDE\lowercase{s}\thanks{\funding{T.~Wang acknowledges the support of the China Scholarship Council (CSC, No.~202506040117) to visit Nanyang Technological University. The research of L.-L.~Wang was partially supported by Singapore MOE AcRF Tier 2 Grant MOE-T2EP20224-0012. The research of S.~Chen was partially supported by the National Natural Science Foundation of China (NSFC, Grant No.~12471341).}}}

\hypersetup{
  pdftitle={A Tensor-Train Tensor Neural Network (TT-TNN) Galerkin Method for High-Dimensional Elliptic PDEs},
  pdfauthor={Tong Wang, Li-Lian Wang, Sheng Chen, and Tao Tang}
}

\author{
Tong Wang\thanks{School of Mathematical Sciences, Beijing Normal University, Beijing, China
(\email{202331130046@mail.bnu.edu.cn}).}
\and
Li-Lian Wang\thanks{Division of Mathematical Sciences, School of Physical and Mathematical Sciences, Nanyang Technological University, 637371, Singapore
(\email{lilian@ntu.edu.sg}).}
\and
Sheng Chen\thanks{Research Center for Mathematics, Faculty of Arts and Sciences, Beijing Normal University, Zhuhai 519087, China; Guangdong-Hong Kong-Macao Joint Laboratory for Mathematical Technology Research and Development, Beijing Normal University, Zhuhai 519087, China
(\email{shengchen@bnu.edu.cn}).}
\and
Tao Tang\thanks{Corresponding author. School of Mathematics and Statistics, Guangzhou Nanfang College, Guangzhou, Guangdong Province, China
(\email{ttang@nfu.edu.cn}).}
}
\usepackage{amsopn}

\renewcommand{\figurename}{Figure}
\crefname{figure}{Figure}{Figures}
\Crefname{figure}{Figure}{Figures}

\begin{document}

\maketitle
\begin{abstract}
Tensor neural networks (TNNs) have proved effective for high-dimensional
partial differential equations (PDEs), particularly by reducing
the integrals over tensor-product domains to one-dimensional Gaussian quadratures without Monte Carlo sampling.
However, the underlying canonical polyadic (CP) representations
may require large ranks, and best
approximations of prescribed CP rank may not exist.
  Here we introduce a new tensor-train tensor neural network (TT-TNN) Galerkin architecture to enhance the approximation capability, stability, and accuracy of TNNs for solving high-dimensional second-order elliptic boundary-value and eigenvalue problems.
  We parameterize the TT cores by one-dimensional neural networks and then
incorporate a matrix $C$ of linear parameters to form a TT-TNN  with
parameters $(\theta,C)$. Such a parameterization naturally suggests an alternating training procedure.
For fixed $\theta$, we determine $C$ by Galerkin projection, while for
fixed $C$, we update $\theta$ using the residual loss, as in TNN methods. In the Galerkin step, the unknown matrix $C$ (whose size is determined by
the bond rank of two neighboring TT cores) is typically small, so we
directly solve the resulting linear systems or eigenvalue problems with proper orthogonal decomposition (POD) stabilization. To handle general variable coefficients and non-separable data, we employ TT-cross approximation to construct highly accurate TT representations tailored to the proposed architecture and training procedure.
Numerical experiments on Dirichlet, Neumann,
variable-coefficient, and eigenvalue problems up to $d = 20$, including
oscillatory solutions with high wave numbers, demonstrate its accuracy.
\end{abstract}


\section{Introduction}
\label{sec:intro}

High-dimensional partial differential equations (PDEs) arise in many-body
quantum mechanics~\cite{MR3822367}, stochastic PDEs~\cite{MR3308418},
uncertainty quantification~\cite{MR2805155}, and computational
finance~\cite{achdou2005computational}.  Standard mesh-based
discretizations, such as finite differences, finite elements, and full
tensor-product spectral methods, require $\mathcal{O}(N^d)$ degrees of
freedom in dimension~$d$ and quickly become intractable due to the curse of
dimensionality.  Although sparse grid methods~\cite{BungartzGriebel2004} and
hyperbolic-cross spectral approximations~\cite{ShenWang2010,ShenYu2010}
reduce this complexity to $\mathcal{O}(N(\log N)^{d-1})$ on structured
domains, the dimension-dependent exponent of $\log N$ and stringent mixed-regularity
assumptions still limit their applicability in higher dimensions or highly
oscillatory regimes.

To avoid mesh generation in high dimensions, deep neural networks have been
widely applied to PDEs, most notably Physics-Informed Neural Networks
(PINNs)~\cite{MR3881695} and the Deep Galerkin method~\cite{MR3874585},
alongside variational and weak formulations such as
the Deep Ritz method~\cite{MR3767958} and weak adversarial networks~\cite{MR4079373}.
While these mesh-free methods flexibly approximate high-dimensional
solutions by minimizing residual or variational losses, evaluating the
involved high-dimensional integrals typically relies on random collocation
or Monte Carlo sampling. For standard Monte Carlo quadrature with $n$
independent samples, the root-mean-square integration error is
$\mathcal{O}(n^{-1/2})$~\cite{MishraMolinaro2023}.

Alongside neural-network solvers, low-rank tensor decompositions provide
another major route to overcoming the curse of dimensionality on structured
domains, achieving storage and operational costs linear
in~$d$ for fixed ranks and mode sizes~\cite{kolda2009tensor,MR3822367}.  In particular, the tensor-train
(TT) format introduced by Oseledets~\cite{oseledets2011tensor} chains
low-dimensional cores through local bond ranks, ensuring that best
approximations subject to TT-rank bounds exist and enabling quasi-optimal constructions
via singular value decompositions as well as approximations by adaptive cross interpolation
(TT-cross)~\cite{MR2566459,savostyanov2011fast,MR3231817}.  Consequently,
both discrete and functional TT representations have been widely applied to
high-dimensional PDEs~\cite{MR3579714,MR4586820,MR3534473,MR3896164}, time
integration~\cite{MR3327359}, and tensor completion~\cite{MR3565572}.

Combining tensor decompositions with neural networks has given rise to
tensor neural networks (TNNs)~\cite{wang2024tensor}, which have proved
effective for solving high-dimensional PDEs.  On tensor-product domains,
TNNs reduce $d$-dimensional integrals to one-dimensional Gaussian
quadratures, thereby avoiding Monte Carlo sampling.  They have been
successfully applied to second-order elliptic boundary-value and eigenvalue
problems~\cite{MR4817725,MR4721564}, as well as
Fokker--Planck~\cite{wang2025tensor}, Schr\"odinger~\cite{zhou2025sum},
time-fractional~\cite{MR5031477}, and Maxwell~\cite{MR5011391} equations.
However, these TNNs rely on canonical polyadic (CP)
representations~\cite{kolda2009tensor} (hereafter CP-TNN): capturing
variable couplings may require large CP ranks, best approximations of
prescribed CP rank may not exist~\cite{MR2447444}, and non-separable PDE
data can be treated by pre-training an auxiliary TNN
interpolant~\cite{li2024tensor,MR4817725}.

To overcome CP limitations, recent works have parameterized TT cores by
neural networks, notably functional tensor-train neural networks
(FTTNN)~\cite{feng2025functional} and frequency-adaptive TT-based
networks~\cite{huang2025frequency} (see also~\cite{vemuri2024functional}),
yet train a matrix product of neural cores end-to-end without a separate
Galerkin solve for the coefficients.  By contrast, Ainsworth and Dong's Galerkin Neural
Networks (GNNs) in low
dimensions~\cite{MR4284418,AinsworthDong2022,AinsworthDong2025} and CP-TNN in high dimensions~\cite{wang2024tensor,MR4721564,MR4817725} show that high variational accuracy
can be achieved by decoupling nonlinear basis generation from linear Galerkin
projection.

These observations motivate the search for a high-dimensional neural PDE
solver that simultaneously
\begin{itemize}[leftmargin=2.2em,itemsep=1pt,topsep=2pt]
\item[{\rm (a)}] leverages well-posed TT representations for
  one-dimensional quadrature and non-separable data without global CP-rank
  bottlenecks; and
\item[{\rm (b)}] retains Galerkin linear--nonlinear decoupling through a
  small, well-conditioned subspace projection rather than pure end-to-end
  gradient training.
\end{itemize}

To achieve both goals, we introduce a \emph{tensor-train tensor neural
network} (TT-TNN) Galerkin architecture for high-dimensional second-order
elliptic boundary-value and eigenvalue problems.  We parameterize the TT
cores by one-dimensional neural networks with parameters $\theta$ and insert
an explicit linear coefficient matrix $C\in\R^{m\times m}$ at an interior
bond of typically small rank~$m$, so that for fixed $\theta$ products of left
and right half-chain functions span an adaptive trial subspace of dimension at most $m^2$
(independent of~$d$ for fixed $m$). The architecture recovers CP-TNN
with diagonal interior cores and diagonal $C$.
Our main contributions are threefold:
\begin{enumerate}[label=(\roman*),leftmargin=2em,itemsep=2pt,topsep=2pt]
\item We formulate the split TT-TNN Galerkin representation $(\theta,C)$ and
  establish its density in Sobolev spaces (Theorem~\ref{thm:Hm-approx}).
\item On the low-dimensional half-chain subspace, we develop an alternating
  scheme coupling a Galerkin (or Rayleigh--Ritz) projection onto a space of dimension at most $m^2$
  for $C$ with residual-loss updates of $\theta$ motivated by a~posteriori
  error bounds.
\item Exploiting the induced Kronecker-product Gram structure, we introduce
  a half-chain proper orthogonal decomposition (POD) stabilization via two
  $m\times m$ eigendecompositions, reducing Galerkin condition numbers by
  several orders of magnitude.
\end{enumerate}

Moreover, for variable coefficients and non-separable data, the TT structure
allows us to replace auxiliary network interpolation in CP-TNN with TT-cross
approximation~\cite{MR2566459,savostyanov2011fast}, reusing the precomputed
data cores across all half-chain quadrature contractions.

The rest of this paper is organized as follows.  Section~\ref{sec: 2}
introduces the TT-TNN representation, its Sobolev density, and an overview
of the alternating Galerkin algorithm.  Section~\ref{sec:tttnn-method}
details the elliptic Galerkin formulation, TT-cross quadrature assembly, POD
stabilization, and residual-based error control.  Section~\ref{sec:5}
presents numerical examples, and Section~\ref{sec:conclusion} concludes the
paper, with the proof of Theorem~\ref{thm:Hm-approx} given in
Appendix~\ref{app:Hm-proof}.

\section{TT-TNN framework}
\label{sec: 2}

We combine neural TT cores with an explicit linear coefficient
matrix $C$. This section introduces the representation, its
approximation properties, and the alternating Galerkin algorithm.

\subsection{Tensor-Train (TT)}
\label{sec:tt-prelim}
Throughout the paper, $d\geq 2$ denotes the spatial dimension and the
computational domain is the open Cartesian product
\begin{equation}
  \Omega \;=\; \Omega_1\times\Omega_2\times\cdots\times\Omega_d,
  \quad
  \Omega_k \;=\; (\alpha_k,\beta_k)\subset\mathbb R,
  \quad k=1,\ldots,d,
  \label{eq:tt-domain}
\end{equation}
with $-\infty<\alpha_k<\beta_k<+\infty$. For each coordinate direction, we denote the two boundary faces by
\begin{align}
\Gamma_{i,\alpha}
&:= \Omega_1\times\cdots\times\Omega_{i-1}\times\{\alpha_i\}
   \times\Omega_{i+1}\times\cdots\times\Omega_d,
   \label{def:boudary:alpha} \\
\Gamma_{i,\beta}
&:= \Omega_1\times\cdots\times\Omega_{i-1}\times\{\beta_i\}
   \times\Omega_{i+1}\times\cdots\times\Omega_d,
   \label{def:boudary:beta}
\end{align}
so that, up to a set of surface measure zero,
$\partial\Omega=\bigcup_{i=1}^d(\Gamma_{i,\alpha}\cup\Gamma_{i,\beta})$.
This face notation is used for  boundary conditions and for the
facewise assembly of boundary integrals.
The data $A,\bm\beta,c,f$ and the eigenvalue $\lambda$
are introduced where they first appear.

Any finite tensor $\mathcal A\in\mathbb R^{n_1\times n_2\times\cdots\times n_d}$
admits an exact tensor-train (TT) decomposition (see Oseledets~\cite{oseledets2011tensor}):
\[
\mathcal A(i_1,i_2,\ldots,i_d)=G^{(1)}(i_1)\,G^{(2)}(i_2)\cdots G^{(d)}(i_d),
\]
where $G^{(k)}(i_k)\in\mathbb R^{r_{k-1}\times r_k}$ and $r_0=r_d=1$.
For $\mathcal A\ne0$, the minimal internal bond dimensions are the
ranks of the successive unfolding matrices of $\mathcal A$.

Replacing the discrete indices $i_k$ by continuous variables
$x_k\in\Omega_k$ gives the {functional TT} representation~\cite{MR3534473,MR3896164}:
\begin{equation}\label{eq:tt-functional}
  \Phi(x_1, x_2, \ldots, x_d)
  =
  G^{(1)}(x_1)\, G^{(2)}(x_2) \cdots G^{(d)}(x_d),
\end{equation}
defined on the tensor-product domain $\Omega$ in \eqref{eq:tt-domain}.
Henceforth, TT refers to functional TT, and each
$G^{(k)}:\Omega_k\to\mathbb R^{r_{k-1}\times r_k}$ is called the
TT-core in $x_k$-direction.
Discrete TT representations of sampled functions and of PDE data are
introduced for quadrature and assembly in \S\ref{sec:4:discrete}.

We collect in Table~\ref{tab:notation}  the
symbols and notation defined above or to be used throughout this paper.

\begin{table}[htbp]
\centering
\caption{Principal symbols and their types.}
\label{tab:notation}
\small
\resizebox{\columnwidth}{!}{%
\begin{tabular}{@{}lll@{}}
\toprule
Symbol & Type & Meaning \\
\midrule
$G^{(k)}(x_k)$ & matrix-valued function $\Omega_k\!\to\!\mathbb R^{r_{k-1}\times r_k}$ & functional TT-core \\
$G^{(k)}(x_k;\theta_k)$ & FNN-parameterized core & neural realization of the core \\
$\bm r=(r_0,\ldots,r_d)$ & integer tuple, $r_0=r_d=1$ & TT bond dimensions \\
$i_{\rm c}=\lfloor d/2\rfloor$ & integer & splitting index \\
$m:=r_{i_{\rm c}}$ & integer & splitting-bond rank \\
$\psi_a^{\rm l},\psi_b^{\rm r}$ & scalar functions & left/right chain generators \\
$C\in\mathbb R^{m\times m}$ & matrix & splitting-bond coefficient matrix \\
$\Phi(\bm x;\theta,C)$ & scalar function & TT-TNN ansatz \\
$V_p(\theta)$ & subspace of $H^1(\Omega)$, $\dim\le p=m^2$ & TT-TNN trial subspace \\
$a_{\rm TT},\ell_{\rm TT}$ & bilinear form and functional & quadrature forms with TT data \\
$\mathbf M^{\rm l},\mathbf M^{\rm r}$ & matrices & left/right quadrature chain-Gram matrices \\
$\mathbf P^{\rm l},\mathbf P^{\rm r}$ & matrices & POD whitening/basis transforms \\
$\widetilde V_p(\theta)$ & subspace of $V_p(\theta)$, $\dim=m_{\rm l}m_{\rm r}$ & retained POD trial subspace \\
\bottomrule
\end{tabular}%
}
\end{table}

\subsection{TT-TNN and its Galerkin variant}
\label{sec:tt-tnn-ansatz}
The TT-cores admit neural-network parameterizations~\cite{feng2025functional}:
\begin{equation}\label{eq:tt-core-fnn}
  G^{(k)}(\cdot;\, \theta_k):\, \Omega_k \;\to\;
  \mathbb{R}^{r_{k-1} \times r_k},
  \end{equation}
with trainable weights and biases $\theta_k$.  Concretely, each core
is a subnetwork of $L$ hidden layers with scalar input $x_k$ and output
dimension $r_{k-1} r_k$:
\begin{equation*}
\begin{split}
\widetilde G^{(k)}(\,x_k\,;\theta_k)
&=
W^{(k)}_{L+1} h^{(k)}_{L} + b^{(k)}_{L+1},\quad
h^{(k)}_\ell=
\sigma\bigl(
W^{(k)}_\ell h^{(k)}_{\ell-1} + b^{(k)}_\ell
\bigr),
\end{split}
\end{equation*}
for $1\le \ell\le L$ with $h^{(k)}_0 = x_k$; throughout we use
$\sigma(t) = \sin t$ as in \cite{sitzmann2020implicit}.  Reshaping the
output into an $r_{k-1}\times r_k$ matrix gives:
\begin{equation*}
G^{(k)}(x_k;\theta_k)
=\mathrm{reshape}\big(\widetilde G^{(k)}(\,x_k\,;\theta_k),[{r_{k-1}, r_k}]\big).
\end{equation*}
This leads to the TT-TNN representation:
\begin{equation}\label{eq:tt-NN-repres}
  \Phi(\bm x;\theta)
  =
  G^{(1)}(x_1;\theta_1)\, G^{(2)}(x_2;\theta_2) \cdots G^{(d)}(x_d;\theta_d)\in {\mathbb R}.
\end{equation}

We further introduce linear parameters in a square matrix $C$, inserted at a designated bond $i_{\rm c}$:
\begin{equation}\label{TT-TNN}
  \Phi(\bs{x};\theta,C)
  =\Big(\prod_{k=1}^{i_{\rm c}}G^{(k)}(x_k;\theta_k)\Big)C
   \Big(\prod_{k=i_{\rm c}+1}^{d}G^{(k)}(x_k;\theta_k)\Big),
\end{equation}
where $C:=C_{i_{\rm c}}=(C_{ab}) \in \mathbb{R}^{r_{i_{\rm c}}\times r_{i_{\rm c}}}$ and matrix products are taken in increasing order.  Unlike existing TT-based networks~\cite{vemuri2024functional,huang2025frequency,feng2025functional}, the explicit $C$ enables a Galerkin projection inside the network; we therefore refer to \eqref{TT-TNN} as the TT-TNN Galerkin method.

\begin{remark}\label{Rmk:Cextension}
    {\em In principle one may insert \(d-1\) square matrices \(C_{i_{\rm c}}\), \(i_{\rm c}=1,\ldots,d-1\), between adjacent TT-cores; for simplicity we consider a single \(C\) at \(i_{\rm c}=\lfloor d/2\rfloor\).  Each matrix admits a Galerkin update with all other parameters fixed.}
\end{remark}

\begin{figure}[htp!]
  \centering
\includegraphics[width=0.70\textwidth]{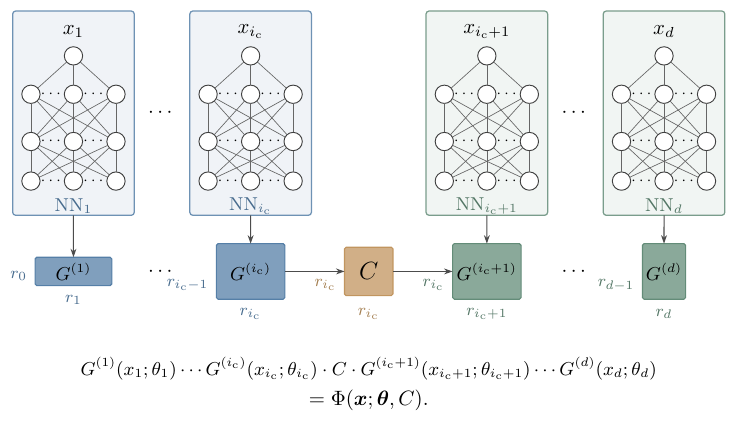}
  \caption{Architecture of the TT-TNN Galerkin network based on \eqref{TT-TNN}--\eqref{eq:tt-tnn-ansatz}.
  Each TT-core $G^{(k)}(x_k;\, \theta_k)$ is parameterized by a
  one-dimensional fully-connected feedforward network $\mathrm{NN}_k$
  with scalar input $x_k$ and a matrix-valued output of size
  $r_{k-1} \times r_k$.
  }
  \label{fig:tt-tnn-arch}
\end{figure}

For notational simplicity,  we denote
$m=r_{i_{\rm c}}$ with  \(i_{\rm c}=\lfloor d/2\rfloor\), and define
\begin{equation*}
  \boldsymbol{\psi}^{\rm l}(\bs{x}^{\rm l};\theta^{\rm l})
  :=\prod_{k=1}^{i_{\rm c}}G^{(k)}(x_k;\theta_k)
  \in\mathbb{R}^{1\times m},\quad
  \boldsymbol{\psi}^{\rm r}(\bs{x}^{\rm r};\theta^{\rm r})
  :=\prod_{k=i_{\rm c}+1}^{d}G^{(k)}(x_k;\theta_k)
  \in\mathbb{R}^{m\times 1},
\end{equation*}
where $\bs x=(\bs x^{\rm l}, \bs x^{\rm r}).$ At times, we also use  the component forms of  these two vector-valued functions:
\begin{equation*}
    \boldsymbol{\psi}^{\rm l}=(\psi^{\rm l}_1,\cdots,\psi^{\rm l}_{m}),\quad
    \boldsymbol{\psi}^{\rm r}=(\psi^{\rm r}_1,\cdots,\psi^{\rm r}_{m})^\top.
\end{equation*}
Then we can reformulate~\eqref{TT-TNN} as the expansion (see Figure~\ref{fig:tt-tnn-arch})
\begin{equation}\begin{aligned}
  \Phi(\bs{x};\theta, C)
  \;&=\;
   \boldsymbol{\psi}^{\rm l}(\bs{x}^{\rm l};\, \theta^{\rm l})\;
  C\;
   \boldsymbol{\psi}^{\rm r}(\bs{x}^{\rm r};\, \theta^{\rm r})
 = \sum_{a=1}^{m} \sum_{b=1}^{m} C_{ab}\,
  \psi_{ab}(\bs{x};\theta),
  \label{eq:tt-tnn-ansatz}
\end{aligned}\end{equation}
where
\[
\psi_{ab}(\bs{x};\theta)={\psi}_a^{\rm l}(\bs{x}^{\rm l};\, \theta^{\rm l})\, {\psi}_b^{\rm r}(\bs{x}^{\rm r};\, \theta^{\rm r}).
\]

Varying the TT ranks and network widths yields the following density
result.  In this theorem and its proof, $m$ denotes the Sobolev order,
independently of the splitting rank $r_{i_{\rm c}}$.

\begin{theorem}[Qualitative $H^m$-density of TT-TNN]
\label{thm:Hm-approx}
Let $d\geq 2$, $m\in\mathbb N$, and $i_{\rm c}=\lfloor d/2\rfloor$,
and assume the activation function
$\sigma\in C^m(\mathbb R)$ is bounded and nonconstant. Then, for
every $u\in H^m(\Omega)$ and every $\varepsilon>0$, there exist
finite, not a priori prescribed, integer TT-ranks
$\bm r=(r_0,r_1,\ldots,r_d)$ with $r_0=r_d=1$, a matrix
$C\in\mathbb R^{r_{i_{\rm c}}\times r_{i_{\rm c}}}$, and
vector-output feedforward neural networks
$\widetilde G^{(k)}(\,\cdot\,;\theta_k):\Omega_k\to
\mathbb R^{r_{k-1}r_k}$, $k=1,\ldots,d$, with activation $\sigma$,
such that the TT-TNN function
\[
  \Phi(\bm x;\theta,C)
  \;=\;
  G^{(1)}(x_1)\cdots G^{(i_{\rm c})}(x_{i_{\rm c}})\,C\,
  G^{(i_{\rm c}+1)}(x_{i_{\rm c}+1})\cdots G^{(d)}(x_d),
\]
where $G^{(k)}(x_k)=G^{(k)}(x_k;\theta_k)\in
\mathbb R^{r_{k-1}\times r_k}$ is obtained by reshaping the
corresponding network output, satisfies
\[
  \bigl\|\,u-\Phi(\,\cdot\,;\theta,C)\,\bigr\|_{H^m(\Omega)}
  \;<\;\varepsilon.
\]
\end{theorem}

The proof is given in Appendix~\ref{app:Hm-proof}.

\subsection{Overview of the TT-TNN Galerkin algorithm}
\label{sec:2:alternating-overview}

For fixed network parameters $\theta$, the generators in
\eqref{eq:tt-tnn-ansatz} span the approximation space
\begin{equation}
  V_p(\theta)
  :=
  \mathrm{span}\,\!\bigl\{\,
   \psi_{ab}(\bs x)= \psi_a^{\rm l}(\bs{x}^{\rm l};\, \theta^{\rm l})\,
    \psi_b^{\rm r}(\bs{x}^{\rm r};\, \theta^{\rm r})
    \;:\; 1 \leq a,\, b \leq m \,
  \bigr\}
  \label{eq:Vp-definition}
\end{equation}
of dimension at most $p:=m^2$, with equality when the left and right
chain families are each linearly independent.  For fixed $\theta$, the
map $C\mapsto\Phi(\cdot;\theta,C)$ is linear from $\mathbb R^{m\times
m}$ onto $V_p(\theta)$ and injective precisely in that case, so the
coefficients in \eqref{eq:tt-tnn-ansatz} are then unique.

\begin{figure}[H]
\centering
\includegraphics[width=0.85\linewidth]
{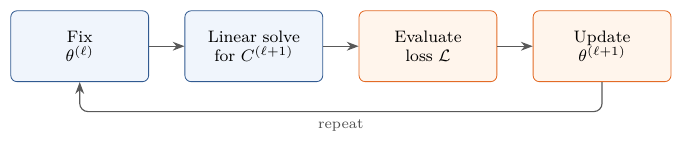}
\caption{Alternating optimization for linear
boundary-value problems. With $\theta$ fixed,
compute $C$ by a linear solve; with $C$ fixed,
evaluate the loss and update $\theta$.
Repeat until the stopping criterion is met.}
\label{fig:alternating-loop}
\end{figure}

\begin{figure}[!tp]
\centering
\begin{tikzpicture}[
  node distance=4mm,
  stage/.style={flowbox, text width=62mm, minimum height=9mm,
    inner ysep=2.5pt},
  steplabel/.style={font=\footnotesize, align=right, left=5pt},
  brace/.style={decorate, decoration={brace, amplitude=4pt},
    line width=0.6pt}
]
\node[stage, datastep] (weak)
  {Continuous weak problem\\$a(u,v)=\ell(v)$};
\node[stage, coefstep, below=of weak] (Vp)
  {Trial and test space for fixed $\theta$\\
   $u_{\rm TT},v_{\rm TT}\in V_p(\theta)$};
\node[stage, coefstep, below=of Vp] (sys)
  {Numerical Galerkin forms and TT assembly\\
   $a_{\rm TT},\ell_{\rm TT}$;
   $\mathbf A,\bm f,\mathbf M^{\rm l},\mathbf M^{\rm r}$};
\node[stage, coefstep, below=of sys] (assm)
  {POD basis and retained trial space\\
   $\widetilde V_p(\theta)\subseteq V_p(\theta)$};
\node[stage, coefstep, below=of assm] (pod)
  {Reduced coefficient solve\\
   $\widetilde{\mathbf A}\widetilde{\bm c}=\widetilde{\bm f}$;
   recover $C$};
\node[stage, netstep, below=of pod] (loss)
  {Residual loss\\
    $\mathcal L(C,\theta)$};
\draw[flowarrow] (weak) -- node[flownote, right]
  {Fix $\theta$; TT-TNN ansatz, \S\ref{sec:4:continuous}} (Vp);
\draw[flowarrow] (Vp) -- node[flownote, right]
  {Quadrature and TT-cross, \S\ref{sec:4:discrete}} (sys);
\draw[flowarrow] (sys) -- node[flownote, right]
  {POD orthogonalization, \S\ref{sec:4:pod}} (assm);
\draw[flowarrow] (assm) -- node[flownote, right]
  {Reduced solve, \S\ref{sec:4:pod}} (pod);
\draw[flowarrow] (pod) -- node[flownote, right]
  {Loss, \S\ref{sec:3:loss}} (loss);
\node[flowbox, netstep, text width=15mm] (upd) at ([xshift=20mm]assm.east)
  {Update $\theta$\\$C$ fixed\\[1pt]
   {\scriptsize\color{black!75}\S\ref{sec:4:alternating}}};
\draw[flowarrow, draw=flowN, rounded corners=4pt]
  (loss.east) -| (upd.south);
\draw[flowarrow, draw=flowN, rounded corners=4pt]
  (upd.north) |- (Vp.east);
\coordinate (bx) at ([xshift=-2.5mm]weak.west);
\draw[brace, draw=flowC] (bx |- Vp.south) -- node[steplabel, text=flowC]
  {Fix $\theta$} (bx |- Vp.north);
\draw[brace, draw=flowC] (bx |- pod.south) -- node[steplabel, text=flowC]
  {Linear solve\\for $C$} (bx |- sys.north);
\draw[brace, draw=flowN] (bx |- loss.south) -- node[steplabel, text=flowN]
  {Evaluate\\loss $\mathcal L$} (bx |- loss.north);
\end{tikzpicture}
\caption{Galerkin realization of the alternating procedure in
Figure~\ref{fig:alternating-loop}, illustrated for the model
problem~\eqref{eq:4:model}.
The coefficient solve is followed by a network update with $C$ fixed.
The residual loss is selected in
\S\ref{sec:3}.}
\label{fig:overview:pipeline}
\end{figure}
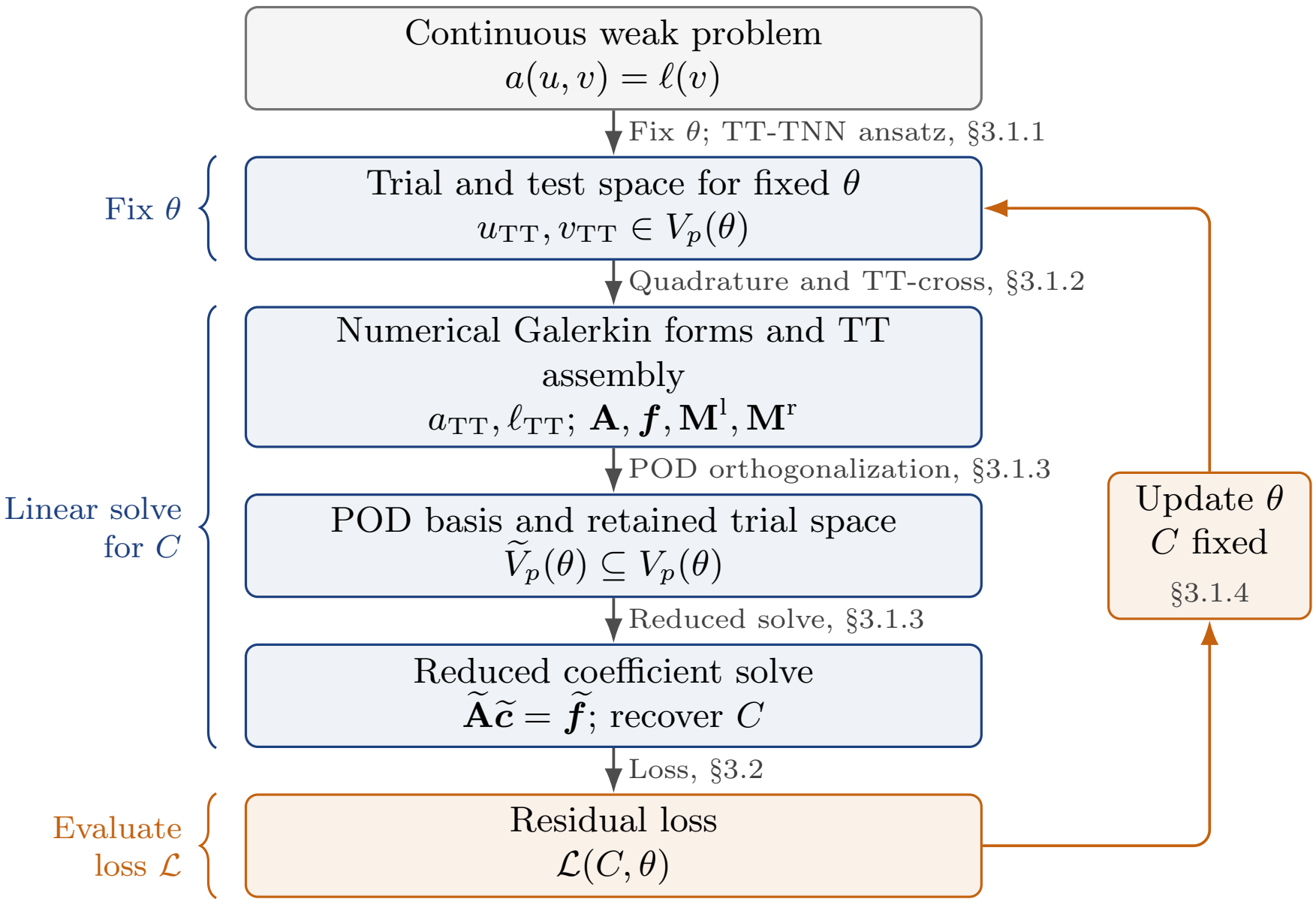

This separation of parameters yields an alternating
Galerkin-network procedure: the coefficient step solves the Galerkin
equations in $V_p(\theta)$ (or its retained POD subspace), and the network step applies a prescribed
number of optimization steps for the selected loss.
Figure~\ref{fig:alternating-loop} summarizes the two steps.
Figure~\ref{fig:overview:pipeline} summarizes the full procedure:
one-dimensional quadrature and TT contractions assemble the system, POD
stabilizes the coefficient solve, and the chosen loss drives the network
update.  Section~\ref{sec:tttnn-method} specializes the framework to
second-order elliptic problems, including boundary conditions and
eigenvalue problems.

\section{TT-TNN Galerkin method for elliptic problems}
\label{sec:tttnn-method}

This section specializes the framework to second-order elliptic
boundary-value and eigenvalue problems.

\subsection{Galerkin formulation and implementation}
\label{sec:4:model-method}

We first introduce the weak problem and its numerical Galerkin
formulation for fixed $\theta$; Gaussian quadrature and TT
representations then define the discrete system.  A retained POD basis
stabilizes the coefficient solve, and the network update follows in
\S\ref{sec:4:alternating}.

\subsubsection{Variational formulation and Galerkin approximation}
\label{sec:4:continuous}
\label{sec:2:weak-problem}

We consider the convection--diffusion--reaction problem with
homogeneous Dirichlet boundary conditions:
\begin{equation}
\begin{cases}
  -\nabla\cdot\bigl(A(\bm x)\nabla u(\bm x)\bigr)
  +\bm\beta(\bm x)\cdot\nabla u(\bm x)
  +c(\bm x)u(\bm x)=f(\bm x),&\bm x\in\Omega,\\
  u(\bm x)=0,&\bm x\in\partial\Omega.
\end{cases}
\label{eq:4:model}
\end{equation}
Let $V:=H_0^1(\Omega)$. Assume that
$A\in L^\infty(\Omega;\mathbb R^{d\times d})$ is symmetric and
satisfies $A(\bm x)\ge\alpha_0 I$ almost everywhere for some
$\alpha_0>0$. Let $\bm\beta\in W^{1,\infty}(\Omega;\mathbb R^d)$,
$c\in L^\infty(\Omega)$, and $f\in L^2(\Omega)$, with
$c-\tfrac12\nabla\cdot\bm\beta\ge0$ almost everywhere in $\Omega$.
Define the bilinear form and load functional by
\begin{equation}
  a(w,v):=\int_\Omega\bigl[(A\nabla w)\cdot\nabla v
    +(\bm\beta\cdot\nabla w)v+cwv\bigr]\,\mathrm d\bm x,
  \quad \ell(v):=\int_\Omega fv\,\mathrm d\bm x.
\label{eq:2:bilinear-form}
\end{equation}
Under these assumptions, $a(\cdot,\cdot)$ is continuous and coercive
on $V$, with $a(v,v)\ge\alpha_0\|\nabla v\|_{L^2(\Omega)}^2$.
The Lax--Milgram theorem gives a unique $u\in V$ satisfying
\begin{equation}
  a(u,v)=\ell(v),\quad\forall v\in V.
  \label{eq:4:weakform}
\end{equation}
As in standard Galerkin methods, we lift inhomogeneous Dirichlet data
and include Neumann fluxes in the load functional through a boundary integral.

To enforce the homogeneous Dirichlet conditions, we replace each
neural core by
\begin{equation}
  \overline G^{(k)}(x_k;\theta_k)
  :=(x_k-\alpha_k)(\beta_k-x_k)\,G^{(k)}(x_k;\theta_k),
  \quad k=1,\ldots,d.
  \label{eq:4:bubble-core}
\end{equation}
For simplicity, we still denote the modified cores by $G^{(k)}$.
Correspondingly, we denote the finite-dimensional space by
$V_p(\theta)$ as in~\eqref{eq:Vp-definition} so that
$V_p(\theta)\subset V$. For fixed $\theta$, we
seek $u_{\rm TT}=\Phi(\bm x;\theta,C)\in V_p(\theta)$, such that
\begin{equation}
  a_{\rm TT}(u_{\rm TT},v_{\rm TT})=\ell_{\rm TT}(v_{\rm TT}),
  \quad\forall v_{\rm TT}\in V_p(\theta).
  \label{eq:ttnn:quadrature-galerkin}
\end{equation}
Equation~\eqref{eq:ttnn:quadrature-forms} defines $a_{\rm TT}$ and
$\ell_{\rm TT}$ as quadrature approximations to $a$ and $\ell$, respectively,
using TT representations of the coefficient and source data.

\subsubsection{TT-cross approximation and Galerkin assembly}
\label{sec:4:discrete}
\label{sec:tt-tnn-quadrature}
\label{sec:tt-tnn-quadrature-1d}
\label{sec:4:ttcross}

For fixed $\theta$, the trial and test functions in
\eqref{eq:ttnn:quadrature-galerkin} already have TT representations.
Let $\mathcal Q$ denote tensor-product Gauss quadrature.
We assume that the coefficients and source can be evaluated at
the quadrature nodes. Let
$\widehat A$, $\widehat{\bm\beta}$, $\widehat c$, and $\widehat f$
denote TT representations of the coefficient and source values on its
grid. For $w,v\in V_p(\theta)$, the discrete counterparts of the
bilinear form and load functional in~\eqref{eq:2:bilinear-form} are
\begin{equation}
\begin{aligned}
  a_{\rm TT}(w,v)
  &:=\mathcal Q\big[
     (\widehat A\nabla w)\cdot\nabla v
     +(\widehat{\bm\beta}\cdot\nabla w)v
     +\widehat c\,wv
     \big],\quad
  \ell_{\rm TT}(v):=\mathcal Q[\widehat f\,v].
\end{aligned}
  \label{eq:ttnn:quadrature-forms}
\end{equation}

On each coordinate interval $[\alpha_k,\beta_k]$, we use a possibly
composite Gauss--Legendre rule with nodes and weights
$\{(x_k^{(n_k)},\omega_k^{(n_k)})\}_{n_k=1}^{N}$. For a multi-index
$\bm n\in\{1,\ldots,N\}^{d}$, set
$\bm x_{\bm n}=(x_1^{(n_1)},\ldots,x_d^{(n_d)})$. Then
\[
  \mathcal Q[h]:=\sum_{\bm n}\omega_{\bm n}h(\bm x_{\bm n}),
  \quad \omega_{\bm n}:=\prod_{k=1}^{d}\omega_k^{(n_k)}.
\]

\paragraph{TT-cross approximation of the problem data}
TT-cross constructs the data representations in~\eqref{eq:ttnn:quadrature-forms}
from function values at adaptively selected quadrature nodes,
avoiding full-grid evaluation when the TT ranks are small~\cite{savostyanov2011fast}. For
the reaction coefficient $c$, this gives
\begin{equation}
  c(\bm x_{\bm n})
  \approx\widehat c(\bm x_{\bm n})
  =G_c^{(1)}(n_1)\cdots G_c^{(d)}(n_d).
  \label{eq:4:ttcross:repr}
\end{equation}
We denote the TT ranks of $\widehat c$ by $r_k^{(c)}$ and treat $f$,
$A_{ij}$, and $(\bm\beta)_i$ in the same way. When separated factors are
available, we sample them directly. For fixed data and quadrature,
we reuse the cores throughout training.

With $N$ nodes per coordinate and TT ranks bounded by $r$, a sweep
that updates one core at a time uses $\mathcal O(dNr^2)$ function
evaluations~\cite{MR2566459}. The total count depends on the ranks
attained and the number of sweeps. For maximum-volume interpolation
sets and sufficiently small best approximation error at the prescribed
TT ranks, Savostyanov's quasioptimality bound~\cite[Theorem~1]{MR3231817}
limits the maximum-norm interpolation error to a multiple of that best error.

Our adaptive sweeps select indices locally, and we assess the resulting
approximation on independent test points in the example below.

\paragraph{Illustration of data compression}
We test the non-separable function on $[-1,1]^{20}$,
\[
\varphi(\bm x)=\exp\Bigl(\sin\Bigl(\sqrt{1+\textstyle\sum_{i=1}^{20}x_i^2}\Bigr)\Bigr).
\]
With 16 Gauss--Legendre nodes on each of eight subintervals, the full grid
has $N=128$ nodes per coordinate and $128^{20}\approx1.4\times10^{42}$
points. At a stopping tolerance of $10^{-12}$, TT-cross used fewer than
$1.6\times10^6$ function evaluations and reached a maximum TT rank
of 13. The relative $\ell^2$ error on $10^5$ independent grid points was
$2.94\times10^{-13}$. Table~\ref{tab:3:ttcross} summarizes the
double-precision run on an NVIDIA A100.

\begin{table}[H]
\centering
\caption{TT-cross compression of $\varphi$ on $[-1,1]^{20}$. The
relative $\ell^2$ error is evaluated on $10^5$ independent grid
points, and function evaluations include internal validation.}
\label{tab:3:ttcross}
\small
\renewcommand{\arraystretch}{1.10}
\setlength{\tabcolsep}{9pt}
\begin{tabular}{cccc}
\toprule
\shortstack{Maximum\\TT rank}
& \shortstack{Relative\\test error}
& \shortstack{Function\\evaluations}
& \shortstack{Build\\time (s)}\\
\midrule
$13$ & $2.94\times10^{-13}$ & $1.57\times10^6$ & $4.98$\\
\bottomrule
\end{tabular}
\end{table}

\paragraph{One-dimensional quadrature for the reaction term}
With the data in TT form, consider the reaction term
$\mathcal Q[\widehat c\,wv]$ in~\eqref{eq:ttnn:quadrature-forms}.
For $w=\Phi(\cdot;\theta,C_w)$ and $v=\Phi(\cdot;\theta,C_v)$,
let $G_w^{(k)}(n_k)$ and $G_v^{(k)}(n_k)$ denote their spatial cores
evaluated at $x_k^{(n_k)}$, with endpoint ranks one. The coefficient
matrices $C_w$ and $C_v$ are retained at the split $i_{\rm c}$
as additional cores with no spatial variable. Using the data cores
in~\eqref{eq:4:ttcross:repr}, we form the one-dimensional quadrature
matrices
\[
  \mathbf T^{(k)}
  :=\sum_{n_k=1}^{N}\omega_k^{(n_k)}
  G_c^{(k)}(n_k)\otimes G_w^{(k)}(n_k)\otimes G_v^{(k)}(n_k).
\]
Following~\cite[Section~4.2]{oseledets2011tensor}, we contract the TT
representation of the pointwise product $\widehat c\,wv$ with the
one-dimensional quadrature weights to obtain
\begin{equation}
\begin{aligned}
  \int_\Omega cwv\,\mathrm d\bm x
  &\approx\mathcal Q[\widehat c\,wv]=\sum_{\bm n}\omega_{\bm n}\widehat c(\bm x_{\bm n})
     w(\bm x_{\bm n})v(\bm x_{\bm n})\\
  &=\Big(\prod_{k=1}^{i_{\rm c}}\mathbf T^{(k)}\Big)
    \left(I_{r_{i_{\rm c}}^{(c)}}\otimes C_w\otimes C_v\right)
    \Big(\prod_{k=i_{\rm c}+1}^{d}\mathbf T^{(k)}\Big).
\end{aligned}
  \label{eq:tt-product-quadrature}
\end{equation}
The middle factor inserts $C_w$ and $C_v$ at the split, and the only
approximation comes from quadrature and the TT representation of $c$.

The entry of $\mathbf T^{(k)}$ with row index
$(\alpha,\beta,\gamma)$ and column index
$(\alpha',\beta',\gamma')$ is
\[
  \sum_{n_k=1}^{N}\omega_k^{(n_k)}
  [G_c^{(k)}(n_k)]_{\alpha\alpha'}
  [G_w^{(k)}(n_k)]_{\beta\beta'}
  [G_v^{(k)}(n_k)]_{\gamma\gamma'},
\]
a one-dimensional Gauss sum of three scalar core entries.
Contraction over the shared TT indices yields a scalar because
the endpoint ranks are one. The load $\ell_{\rm TT}(v)$ uses the
analogous two-factor contraction of $\widehat f$ and $v$.

\paragraph{Diffusion and convection terms}
The diffusion term in~\eqref{eq:ttnn:quadrature-forms} requires the
gradients of $w$ and $v$, and the convection term requires the
gradient of $w$. Since each neural core depends on a single
coordinate, differentiation with respect to $x_k$ acts only on
$G^{(k)}$. For $k\le i_{\rm c}$ and any integer $\nu\ge1$ for which
the derivative exists,
\begin{equation}
  \partial_{x_k}^{\nu}\Phi(\bm x;\theta,C)
  =G^{(1)}\cdots\partial_{x_k}^{\nu}G^{(k)}\cdots
   G^{(i_{\rm c})}\,C\,
   G^{(i_{\rm c}+1)}\cdots G^{(d)}.
  \label{eq:tt-tnn-derivative}
\end{equation}
The same rule applies to cores to the right of $C$. Mixed derivatives
are obtained by differentiating each corresponding core. Boundary
factors are included in the cores and differentiated with them.

At the quadrature nodes, define the sampled cores by
\begin{equation}
  \mathsf G^{(k)}_{[\nu]}(n_k;\theta_k)
  :=\partial_{x_k}^{\nu}G^{(k)}(x_k;\theta_k)
    \big|_{x_k=x_k^{(n_k)}},
  \quad \nu=0,1,\ldots.
  \label{eq:ttnn:sampled-neural-cores}
\end{equation}
These nodal values and derivatives are obtained directly from the
one-dimensional neural cores. In the contraction for $\widehat A_{ij}$,
take $\nu=1$ in the $j$th trial core and the $i$th test core.
For $(\widehat{\bm\beta})_j$, take $\nu=1$ only in the $j$th trial core.
All other neural cores enter through their values ($\nu=0$), as in
the reaction term~\eqref{eq:tt-product-quadrature}.

\paragraph{Galerkin matrix and load vector}
For fixed $\theta$, write
\[
  u_{\rm TT}(\bm x)
  =\sum_{a,b=1}^{m}C_{ab}\psi_{ab}(\bm x;\theta).
\]
Substituting this expansion into~\eqref{eq:ttnn:quadrature-galerkin}
and choosing each generator $\psi_{a'b'}$ as a test function gives,
by bilinearity,
\begin{equation}
\begin{aligned}
  & \mathbf A(\theta)\bm c=\bm f(\theta),
  \quad {\rm where} \;\;  \bm c=\operatorname{vec}(C)\;\; {\rm and}\\
  &(\mathbf A)_{(a',b'),(a,b)}=a_{\rm TT}(\psi_{ab},\psi_{a'b'}),\quad
  (\bm f)_{(a',b')}=\ell_{\rm TT}(\psi_{a'b'}).
\end{aligned}
  \label{eq:ttnn:quadrature-system}
\end{equation}
Rows correspond to test functions and columns to trial functions,
and $\operatorname{vec}$ stacks the columns of $C$.

\paragraph{Assembly for scalar diffusion}

To illustrate the assembly, consider $A=aI$, $a\ge\alpha_0>0$, with
constant $\bm\beta$ and $c=c_0\ge0$. Using the same coordinate split at
$i_{\rm c}$ as the trial functions, write
\begin{equation}
\widehat a(\bm x_{\bm n})
=
\sum_{\rho=1}^{r_{i_{\rm c}}^{(a)}}
\mathsf a_\rho^{\rm l}(\bm n^{\rm l})
\mathsf a_\rho^{\rm r}(\bm n^{\rm r}).
  \label{eq:4:scalar-data-split}
\end{equation}
The factors are obtained by contracting the corresponding data cores. Here
$\bm n^{\rm l}$ and $\bm n^{\rm r}$ index the two coordinate groups, whose
quadrature rules are denoted by $\mathcal Q^{\rm l}$ and $\mathcal Q^{\rm
r}$.

Define the weighted left mass and stiffness matrices by
\begin{equation}
\begin{aligned}
(\mathbf M_\rho^{\rm l})_{a'a}
&:=\mathcal Q^{\rm l}
[\mathsf a_\rho^{\rm l}\psi_{a'}^{\rm l}\psi_a^{\rm l}],\quad
(\mathbf K_\rho^{\rm l})_{a'a}
:=\sum_{k\le i_{\rm c}}\mathcal Q^{\rm l}
[\mathsf a_\rho^{\rm l}
\partial_{x_k}\psi_{a'}^{\rm l}
\partial_{x_k}\psi_a^{\rm l}],
\end{aligned}
  \label{eq:4:scalar-weighted-half-chain}
\end{equation}
with analogous right matrices using the coordinates $k>i_{\rm c}$.

The unweighted Gram matrices used for POD in \S\ref{sec:4:pod} are
\begin{equation}
(\mathbf M^{\rm l})_{a'a}
:=\mathcal Q^{\rm l}[\psi_{a'}^{\rm l}\psi_a^{\rm l}],
\quad
(\mathbf M^{\rm r})_{b'b}
:=\mathcal Q^{\rm r}[\psi_{b'}^{\rm r}\psi_b^{\rm r}].
  \label{eq:4:unweighted-half-chain-discrete}
\end{equation}
They depend only on the current generators and quadrature. The convection
matrix is defined by $(\mathbf B^{\rm l})_{a'a}:=\sum_{k\le i_{\rm
c}}(\bm\beta)_k\mathcal Q^{\rm l}[\psi_{a'}^{\rm
l}\partial_{x_k}\psi_a^{\rm l}]$, with $\mathbf B^{\rm r}$ defined
analogously. The load entries are $(\mathbf F)_{a'b'}:=\mathcal Q[\widehat
f\,\psi_{a'}^{\rm l}\psi_{b'}^{\rm r}]$, with $\bm
f=\operatorname{vec}(\mathbf F)$. All blocks and load entries are
evaluated by TT contractions as in~\eqref{eq:tt-product-quadrature}.

With $C$ vectorized column by column as
in~\eqref{eq:ttnn:quadrature-system}, the assembled matrix is
\begin{equation}
\begin{aligned}
\mathbf A
={}&\sum_{\rho=1}^{r_{i_{\rm c}}^{(a)}}
\left(
\mathbf M_\rho^{\rm r}\otimes\mathbf K_\rho^{\rm l}
+\mathbf K_\rho^{\rm r}\otimes\mathbf M_\rho^{\rm l}
\right)\\
&+\mathbf M^{\rm r}\otimes\mathbf B^{\rm l}
+\mathbf B^{\rm r}\otimes\mathbf M^{\rm l}
+c_0\mathbf M^{\rm r}\otimes\mathbf M^{\rm l}.
\end{aligned}
  \label{eq:4:discrete-system}
\end{equation}
This is the Galerkin matrix in~\eqref{eq:ttnn:quadrature-system} for the
stated coefficients. The variable-coefficient experiment in
\S\ref{sec:5:variable} uses $\bm\beta=0$ and $c_0=0$.

For a Dirichlet lifting $\Phi_b$ in differentiable TT form, the same
contractions give the load $\ell_{\rm TT}(v)-a_{\rm TT}(\Phi_b,v)$ for
the homogeneous correction.
Here, for $v\in V_p(\theta)$, we define $a_{\rm TT}(\Phi_b,v)$ by setting
$w=\Phi_b$ in the quadrature formula~\eqref{eq:ttnn:quadrature-forms}.
For a prescribed Neumann flux $g$, we take
$V=H^1(\Omega)$, omit the boundary factors in~\eqref{eq:4:bubble-core},
and evaluate $\int_{\partial\Omega}gv\,\mathrm ds$ by facewise quadrature.
For the Neumann problems considered here, we assume that $a$ is coercive
on $H^1(\Omega)$, as it is when $\bm\beta=0$ and $c\ge c_0>0$.

The assembled matrix and the unweighted Gram matrices are now
available for the current $\theta$.

\subsubsection{POD orthogonalization and reduced Galerkin solve}
\label{sec:4:pod}

The system~\eqref{eq:ttnn:quadrature-system} can be difficult to solve
accurately when the generators of $V_p(\theta)$ are nearly linearly
dependent. For fixed $\theta$, we apply POD to the left and right
generating families using the Gram matrices $\mathbf M^{\rm l}$ and
$\mathbf M^{\rm r}$ in~\eqref{eq:4:unweighted-half-chain-discrete}.
The Gram matrix of the product generators is
$\mathbf M^{\rm r}\otimes\mathbf M^{\rm l}$, so we can
orthonormalize the two families separately while preserving the
product structure.

For each side, compute
\begin{equation}
  \mathbf M^s=\mathbf Q^s\boldsymbol\Lambda^s(\mathbf Q^s)^\top,
  \quad s\in\{{\rm l},{\rm r}\},
  \label{eq:4:pod-eig}
\end{equation}
with eigenvalues in nonincreasing order. Assume $\lambda_1^s>0$
on each side. For a relative threshold
$0\le\varepsilon_{\rm pod}\le1$, retain those satisfying
$\lambda_i^s>0$ and
$\lambda_i^s\ge\varepsilon_{\rm pod}\lambda_1^s$.
Let $m_s$ be their number, and let
$\mathbf Q^{s\prime}$ and $\boldsymbol\Lambda^{s\prime}$ contain the
retained eigenvectors and eigenvalues. The basis transforms
\begin{equation}
  \mathbf P^s:=(\boldsymbol\Lambda^{s\prime})^{-1/2}
  (\mathbf Q^{s\prime})^\top\in\mathbb R^{m_s\times m}
  \label{eq:4:pod-transforms}
\end{equation}
satisfy
\begin{equation}
  \mathbf P^s\mathbf M^s(\mathbf P^s)^\top=\mathbf I_{m_s}.
  \label{eq:4:pod-orthog}
\end{equation}
Define the retained chain functions by
\begin{equation}
  \widetilde\psi_i^s:=\sum_{a=1}^{m}(\mathbf P^s)_{ia}\psi_a^s,
  \quad 1\le i\le m_s.
  \label{eq:4:pod-bases}
\end{equation}
By~\eqref{eq:4:pod-orthog} and the tensor-product quadrature, their
products are orthonormal under the quadrature pairing and form a basis of
\begin{equation}
  \widetilde V_p(\theta)
  :=\operatorname{span}\!\left\{
  \widetilde\psi_i^{\rm l}\widetilde\psi_j^{\rm r}:
  1\le i\le m_{\rm l},\ 1\le j\le m_{\rm r}
  \right\}\subseteq V_p(\theta),
  \label{eq:4:pod-space}
\end{equation}
which has dimension $m_{\rm l}m_{\rm r}$.

The coefficient step solves the same numerical Galerkin problem in
this retained space: find
$\widetilde u_{\rm TT}\in\widetilde V_p(\theta)$ such that
\begin{equation}
  a_{\rm TT}(\widetilde u_{\rm TT},\widetilde v_{\rm TT})
  =\ell_{\rm TT}(\widetilde v_{\rm TT}),
  \quad\forall\widetilde v_{\rm TT}\in\widetilde V_p(\theta).
  \label{eq:ttnn:pod-galerkin}
\end{equation}
Here $a_{\rm TT}$ and $\ell_{\rm TT}$ are the forms
in~\eqref{eq:ttnn:quadrature-forms}, with the same quadrature and data
TT approximations. Coercivity on $V_p(\theta)$, when available, is
inherited by this subspace.

Write
\[
  \widetilde u_{\rm TT}
  =\sum_{i=1}^{m_{\rm l}}\sum_{j=1}^{m_{\rm r}}
  \widetilde C_{ij}\widetilde\psi_i^{\rm l}\widetilde\psi_j^{\rm r},
  \quad \widetilde{\bm c}:=\operatorname{vec}(\widetilde C).
\]
With $\mathbf P:=\mathbf P^{\rm r}\otimes\mathbf P^{\rm l}$,
the coefficients in the original generating family satisfy
$\bm c=\mathbf P^\top\widetilde{\bm c}$.
Testing with the retained basis gives
$\mathbf P(\mathbf A\mathbf P^\top\widetilde{\bm c}-\bm f)=0$.
Thus the matrix and load of the retained problem are
\begin{equation}
  \widetilde{\mathbf A}=\mathbf P\mathbf A\mathbf P^\top,
  \quad \widetilde{\bm f}=\mathbf P\bm f,
  \quad\mathbf P\in\mathbb R^{m_{\rm l}m_{\rm r}\times m^2},
  \label{eq:4:pod-system}
\end{equation}
and the coefficient solve has $m_{\rm l}m_{\rm r}\le m^2$ unknowns:
\begin{equation}
  \widetilde{\mathbf A}\widetilde{\bm c}
  =\widetilde{\bm f},
  \quad \widetilde C\in\mathbb R^{m_{\rm l}\times m_{\rm r}}.
  \label{eq:4:pod-solve}
\end{equation}
For the subsequent network update, the solution is represented in
the original TT-TNN form $\widetilde u_{\rm TT}=\Phi(\cdot;\theta,C)$
with
\begin{equation}
  C=(\mathbf P^{\rm l})^\top\widetilde C\mathbf P^{\rm r}.
  \label{eq:4:pod-recover}
\end{equation}

\begin{figure}[H]
  \centering
  \includegraphics[width=0.60\textwidth]
    {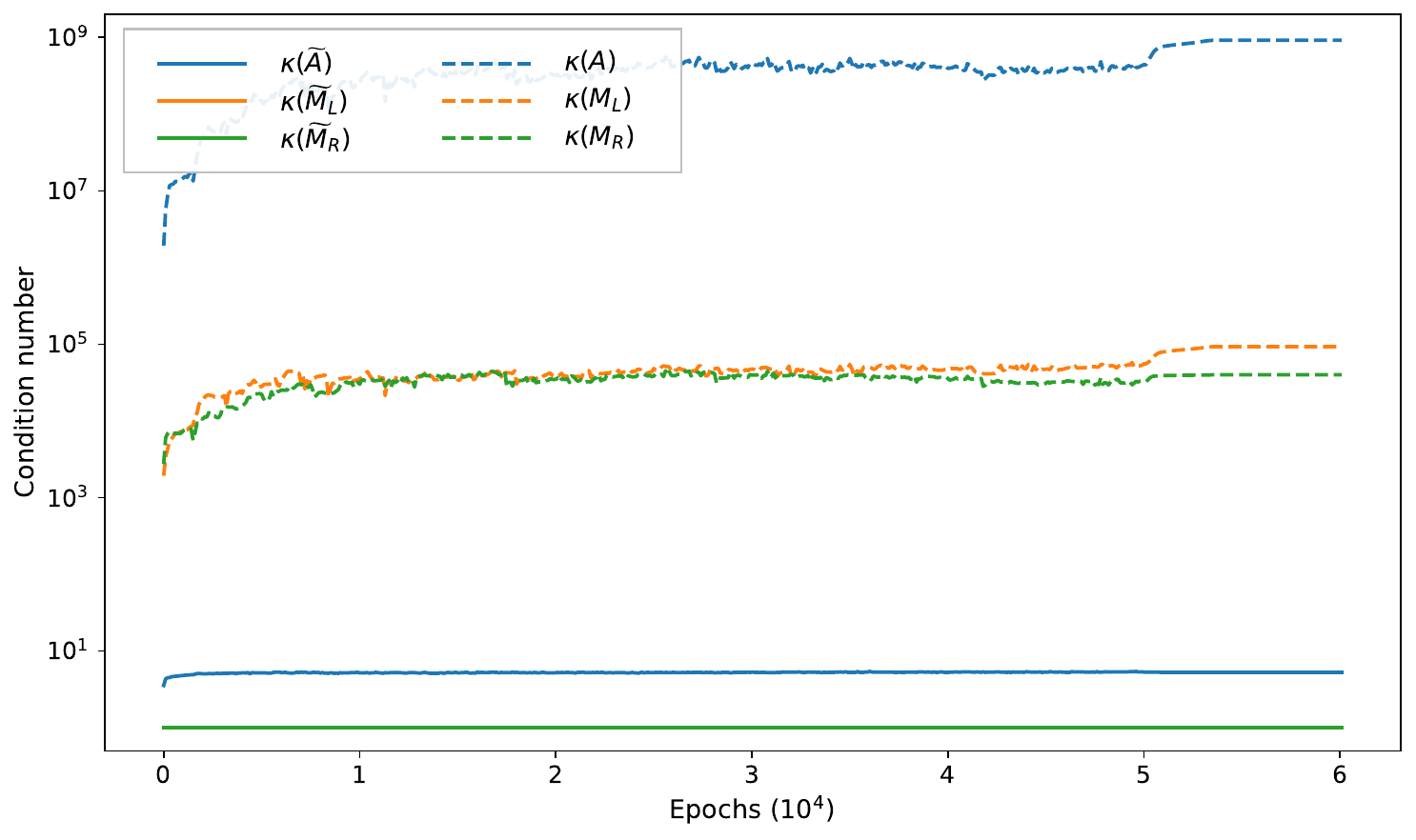}
  \caption{Condition numbers of the left and right chain-Gram matrices
  and of the Galerkin matrix, before and after the POD transform, during
  the ten-dimensional variable-coefficient experiment. Tildes denote
  POD-transformed quantities. The figure labels $L,R$ correspond to
  the superscripts $\mathrm l,\mathrm r$ used here.}
  \label{fig:pod-conditioning}
\end{figure}

If all modes are retained and both Gram matrices are nonsingular,
$\mathbf P$ is invertible and $\widetilde V_p(\theta)=V_p(\theta)$:
the change of basis leaves the numerical Galerkin solution unchanged.
Discarding nonredundant modes reduces the trial space and generally
changes the approximation.
Figure~\ref{fig:pod-conditioning} shows the observed reduction in
condition numbers by several orders of magnitude in the
ten-dimensional variable-coefficient experiment.

\subsubsection{Alternating optimization}
\label{sec:4:alternating}

At each outer iteration, the quadrature-based Galerkin problem is
solved in the current retained POD space $\widetilde V_p(\theta)$,
and the coefficient matrix of the trial space is recovered
by~\eqref{eq:4:pod-recover}. With this matrix fixed, the network
parameters are updated using the residual loss selected in
Section~\ref{sec:3}.
The coefficient step enforces the Galerkin equations; it does not,
in general, minimize this residual loss with respect to the
coefficients.

We take a prescribed number of Adam or L-BFGS steps with the
coefficient matrix fixed. Gradients are evaluated through the loss,
without differentiating through the Galerkin solve. After the
network parameters change, the quadrature contractions and the
coefficient solve are repeated at the next outer iteration.
The stopping criterion is evaluated after the coefficient solve.

\begin{remark}[Problem-dependent assembly and coefficient solves]
\label{sec:4:variable}
\label{sec:4:eigenvalue}
Coefficient data and boundary conditions enter the coefficient step
through the assembly and trial-space choices of
\S\ref{sec:4:discrete} and \S\ref{sec:4:continuous}.

For the symmetric eigenvalue problem of \S\ref{sec:3:eig},
outer iteration $\ell$ fixes $\theta^{(\ell)}$ and assembles
$\mathbf A^{(\ell)}$ and the quadrature mass matrix
$\mathbf M^{(\ell)}=\mathbf M^{{\rm r},(\ell)}
\otimes\mathbf M^{{\rm l},(\ell)}$ in the current trial space.
If $\mathbf M^{(\ell)}$ is positive definite, the unreduced
formulation of the smallest Ritz pair is
\[
 \mathbf A^{(\ell)}\bm c^{(\ell+1)}
 =\lambda_p^{(\ell+1)}\mathbf M^{(\ell)}\bm c^{(\ell+1)},
 \quad
 (\bm c^{(\ell+1)})^\top\mathbf M^{(\ell)}\bm c^{(\ell+1)}=1.
\]
Since $\mathbf P\mathbf M^{(\ell)}\mathbf P^\top=\mathbf I$, the
computation is carried out in the retained POD basis as
\[
 \widetilde{\mathbf A}\widetilde{\bm c}^{(\ell+1)}
 =\lambda_p^{(\ell+1)}\widetilde{\bm c}^{(\ell+1)},
 \quad
 \|\widetilde{\bm c}^{(\ell+1)}\|_2=1,
 \quad
 \bm c^{(\ell+1)}
 =\mathbf P^\top\widetilde{\bm c}^{(\ell+1)},
\]
which is equivalent to the unreduced formulation when the transform is
invertible and no mode is discarded, and is otherwise the eigenvalue
problem of the retained space. The eigenfunction associated with
$\lambda_p$ has unit quadrature norm and hence unit $L^2$ norm when
the mass matrix is exact.
We then hold both $C^{(\ell+1)}$ and $\lambda_p^{(\ell+1)}$ fixed
and take exactly one gradient step in $\theta$, using
$\mathcal L_{\rm eig}(\lambda_p^{(\ell+1)}, \Phi(\cdot; \theta, C^{(\ell+1)}))$ from \S\ref{sec:3:eig}.
The gradient is evaluated at $\theta^{(\ell)}$ without
differentiating through the eigensolve or updating the Rayleigh
quotient. The matrices and the normalized Ritz pair are recomputed
at the next outer iteration.
\end{remark}

\subsection{Residual losses and error control}\label{sec:3:loss}
\label{sec:3}

The Galerkin step determines $C$ by enforcing the discrete equations
in the current test space. With $C$ fixed, the network step uses the
residual of the differential equation to update $\theta$ and improve
the trial space. Following the a~posteriori neural approach
of Wang et al.~\cite{MR4817725}, we use classical error estimates to
specify these losses and their weights. We use the canonical flux
$A\nabla\Phi$ in these estimates.

We retain the coefficient assumptions of Section~\ref{sec:4:continuous}
and write $\|\cdot\|_0$ for the continuous $L^2(\Omega)$ norm. For
$\Phi\in H^1(\Omega)$ with $A\nabla\Phi\in H(\diver;\Omega)$ and
$s\in L^2(\Omega)$, define
\begin{equation}\label{eq:residual}
 R(\Phi;s):=s+\nabla\cdot(A\nabla\Phi)-\bs\beta\cdot\nabla\Phi-c\Phi.
\end{equation}
Here $s=f$ for boundary-value problems and $s=\lambda_p\Phi$ for the
eigenvalue problem. For $\bs\beta=0$ and $c\ge0$, set
$\|v\|_a^2:=(A\nabla v,\nabla v)_\Omega+(cv,v)_\Omega$.
Let $C_F$ satisfy $\|v\|_0\le C_F\|\nabla v\|_0$ on $H_0^1(\Omega)$;
on the box~\eqref{eq:tt-domain},
$C_F=(\pi^2\sum_{k=1}^d(\beta_k-\alpha_k)^{-2})^{-1/2}$.
For the Dirichlet and eigenvalue estimates, take $w=c^{-1/2}$ when
$c\ge c_0>0$. When only $c\ge0$ is assumed, use the Friedrichs weight
$w=C_F/\sqrt{\alpha_0}$, which also covers $c=0$.

\subsubsection{Boundary-value problems}\label{sec:3:bvp}

The Dirichlet bound is the canonical-flux specialization of the
functional estimates in~\cite{RepinSauter2006,MR4817725}; the Friedrichs
alternative is described in~\cite{zbMATH05292566,MR4817725}.

\begin{theorem}[Dirichlet problems]\label{thm:dir}
Let $\bs\beta=0$ and $c\ge0$, and let $u\in H^1(\Omega)$ solve
$-\nabla\cdot(A\nabla u)+cu=f$ with trace $g$. If $\Phi\in H^1(\Omega)$
has the same trace and $A\nabla\Phi\in H(\diver;\Omega)$, then
\begin{equation}\label{eq:boundD}
 \|u-\Phi\|_a\le\mathcal L_D(\Phi),\quad \mathcal L_D(\Phi):=\|wR(\Phi;f)\|_0.
\end{equation}
\end{theorem}

For inhomogeneous Dirichlet data, take $\Phi=\Phi_0+\Phi_b$, where
$\Phi_0\in V_p(\theta)\subset H_0^1(\Omega)$ and the lifting
$\Phi_b\in H^1(\Omega)$ has trace $g$ and satisfies
$A\nabla\Phi_b\in H(\diver;\Omega)$.

For the Neumann problem with $c\ge c_0>0$, we define the smallest Steklov
eigenvalue by
\begin{equation}\label{eq:steklov}
 \lambda_{\mathrm S}:=\inf_{\substack{v\in H^1(\Omega)\\\|v\|_{0,\partial\Omega}\ne0}}
 \frac{\|v\|_a^2}{\|v\|_{0,\partial\Omega}^2}>0.
\end{equation}
The corresponding boundary-defect estimate follows from the
canonical-flux choice in Wang et al.~\cite{MR4817725}.

\begin{theorem}[Neumann problems]\label{thm:neu}
Let $\bs\beta=0$, $c\ge c_0>0$ and $g\in L^2(\partial\Omega)$, and let
$u\in H^1(\Omega)$ solve $-\nabla\cdot(A\nabla u)+cu=f$ with
$(A\nabla u)\cdot\bs n=g$. If $\Phi\in H^1(\Omega)$ satisfies
$A\nabla\Phi\in H(\diver;\Omega)$ and
$(A\nabla\Phi)\cdot\bs n\in L^2(\partial\Omega)$, then
\begin{equation}\label{eq:boundN}
\begin{aligned}
 &\|u-\Phi\|_a\le(1+\lambda_{\mathrm S}^{-1})^{1/2}\mathcal L_N(\Phi),\quad {\rm where}\\[4pt]
 &\mathcal L_N(\Phi):=\big(\|c^{-1/2}R(\Phi;f)\|_0^2+
 \|g-(A\nabla\Phi)\cdot\bs n\|_{0,\partial\Omega}^2\big)^{1/2}.
\end{aligned}
\end{equation}
\end{theorem}

For convection--diffusion--reaction problems, the following bound is a
standard consequence of coercivity and the Friedrichs inequality, within
the functional residual framework of Nicaise and Repin~\cite{NicaiseRepin2008}.

\begin{proposition}[Convection--diffusion--reaction]\label{prop:cdr}
Let $u$ solve~\eqref{eq:4:model} and let $\Phi\in H_0^1(\Omega)$ satisfy
$A\nabla\Phi\in H(\diver;\Omega)$. With
$\|v\|_{\mathrm{cdr}}^2:=a(v,v)=(A\nabla v,\nabla v)_\Omega
+((c-\tfrac12\nabla\cdot\bs\beta)v,v)_\Omega$ on $H_0^1(\Omega)$,
\begin{equation}\label{eq:boundCDR}
 \|u-\Phi\|_{\mathrm{cdr}}\le\frac{C_F}{\sqrt{\alpha_0}}\mathcal L_{\mathrm{cdr}}(\Phi),\quad
 \mathcal L_{\mathrm{cdr}}(\Phi):=\|R(\Phi;f)\|_0.
\end{equation}
\end{proposition}

These boundary-value estimates apply to every approximation satisfying
the stated trace and regularity conditions, including the network update
with $C$ fixed.

\subsubsection{Eigenvalue problem}\label{sec:3:eig}

Consider $-\nabla\cdot(A\nabla u)+cu=\lambda u$ with homogeneous Dirichlet
data, $\bs\beta=0$ and $c\ge0$. Let $\lambda_1\le\lambda_2\le\cdots$ be
its eigenvalues and let $E_1$ be the $a$-orthogonal projection onto the
first eigenspace. The spectral-gap estimate below follows the canonical-flux
estimate of Wang et al.~\cite{MR4817725}, using the Friedrichs alternative
when needed. The quadratic eigenvalue bound is classical in Galerkin
spectral approximation~\cite{zbMATH00996050}.

\begin{theorem}[First eigenpair]\label{thm:eig}
Let $(\lambda_p,\Phi)$ be the smallest Ritz pair in the current conforming
trial space $V_p\subset H_0^1(\Omega)$, with $\|\Phi\|_0=1$,
$\lambda_p=a(\Phi,\Phi)$ and
$A\nabla\Phi\in H(\diver;\Omega)$. Assume
$\lambda_1<\lambda_2$ and $\lambda_p<\lambda_2$. Then
\begin{equation}\label{eq:boundEig}
 \|\Phi-E_1\Phi\|_a\le\frac{\lambda_2}{\lambda_2-\lambda_p}\mathcal L_{\mathrm{eig}}(\lambda_p,\Phi),\quad
 \mathcal L_{\mathrm{eig}}(\lambda_p,\Phi):=\|wR(\Phi;\lambda_p\Phi)\|_0,
\end{equation}
\begin{equation}\label{eq:boundEigval}
 0\le\lambda_p-\lambda_1\le\|\Phi-E_1\Phi\|_a^2
 \le\Big(\frac{\lambda_2}{\lambda_2-\lambda_p}\Big)^2\mathcal L_{\mathrm{eig}}(\lambda_p,\Phi)^2.
\end{equation}
\end{theorem}

These bounds concern a Ritz pair normalized in the continuous $L^2$
inner product, with $\lambda_p=a(\Phi,\Phi)$, before the network
update. As specified in Remark~\ref{sec:4:eigenvalue}, each outer
iteration holds $C$ and $\lambda_p$ fixed for exactly one gradient
step in $\theta$; the next coefficient step re-enforces the
corresponding quadrature-based relations in the retained POD space.
Transferring the bounds to that computed pair requires accounting for
the quadrature and data approximation of \S\ref{sec:4:discrete}.

\subsubsection{Training losses}\label{sec:loss-summary}

The network step uses $\mathcal L_D$, $\mathcal L_N$,
$\mathcal L_{\mathrm{cdr}}$ and $\mathcal L_{\mathrm{eig}}$ defined above.
Fixed multiplicative factors are omitted in training. In particular, for
$c=0$ the Dirichlet and eigenvalue losses reduce to the unweighted
residual norms. For $c\ge c_0>0$, the Neumann loss retains its volume and boundary weights,
while the external Steklov factor is omitted.
When an applicable a~posteriori bound is unavailable, the strong residual
can still be minimized as a training objective, as in~\cite{MR3881695,chen2026spectral}.
Its error-control properties depend on the stability of the underlying
problem~\cite{MishraMolinaro2023}.

We evaluate the residual integrals by tensor-product Gauss--Legendre
quadrature, using the one-dimensional core derivatives
and TT contractions of Section~\ref{sec:4:discrete}.
For smooth scalar diffusion $A=aI$, the residual involves
$\nabla\cdot(a\nabla\Phi)=a\Delta\Phi+\nabla a\cdot\nabla\Phi$.
Neumann boundary
terms are integrated face by face, evaluating the normal-direction core
at the endpoint. The numerical losses include quadrature and data TT
approximation errors, as in the Galerkin assembly.

\section{Numerical examples}
\label{sec:5}
We run our experiments on a single NVIDIA A100 GPU in double precision.
Network parameters are trained by Adam~\cite{kingma2015adam} for
$5\times 10^{4}$ epochs, followed by L-BFGS at learning rate $0.3$ for
$10^{4}$ epochs; unless stated otherwise this schedule is used throughout
and only the Adam learning rate is reported per example.

\paragraph{TT-TNN architecture}
The one-dimensional subnetworks parameterizing the TT-cores are FNNs
with three hidden layers of 100 neurons each and sine
activation~\cite{sitzmann2020implicit}; the TT-TNN is split at
$i_{\rm c}=\lfloor d/2\rfloor$.

\paragraph{Quadrature default}
The 1-D quadrature is Gauss--Legendre with $16$ nodes per
subinterval throughout this paper (cf.~\S\ref{sec:tt-tnn-quadrature-1d}).

\paragraph{TT-cross}
For non-separable source terms and variable coefficients,
we use the TT-cross implementation
of the \texttt{tntorch} package~\cite{zbMATH07892087}; tolerances
and resulting TT-ranks are reported per example.

\paragraph{POD threshold}
Whenever POD preconditioning is used, the relative truncation
threshold of \S\ref{sec:4:pod} is fixed at
$\varepsilon_{\rm pod}=10^{-12}$.

\paragraph{Baseline comparisons}
The sources of the CP-TNN comparison data are specified in the
corresponding examples.

\paragraph{Error metrics}
Let $\Phi^* := \Phi(\cdot;\theta^*,C^*)$ denote the trained TT-TNN
approximation to the exact solution~$u$. For boundary-value problems,
we report the relative $L^2(\Omega)$ and $H^1(\Omega)$-seminorm errors
\[
  e_{L^2} := \frac{\|u - \Phi^*\|_{L^2(\Omega)}}{\|u\|_{L^2(\Omega)}},
  \quad
  e_{H^1} := \frac{|u - \Phi^*|_{H^1(\Omega)}}{|u|_{H^1(\Omega)}},
\]
where $|v|_{H^1(\Omega)} := \|\nabla v\|_{L^2(\Omega)}$, evaluated by
the tensor-product Gauss--Legendre quadrature of~\S\ref{sec:4:discrete}
with~$u$ (and~$\nabla u$) represented on the quadrature grid in exact or
high-accuracy TT-cross form.

\subsection{Dirichlet boundary-value problem with a non-separable source}
\label{sec:5:non-sep}
Following~\cite{li2024tensor}, we consider
\begin{equation}\label{eq:5:non-sep}
-\Delta u = f ~\text{ in } ~\Omega = (-1,1)^d,
\quad u = 0 ~\text{ on } ~\partial\Omega.
\end{equation}
Here $c=0$, so the Dirichlet loss in~\eqref{eq:boundD} reduces
to $\|R(\Phi;f)\|_0$ up to the constant factor $C_F/\sqrt{\alpha_0}$.
The manufactured solution is
\begin{equation}\label{eq:5:non-sep-exact}
u(\bm{x}) = \exp\!\big(\textstyle\prod_{i=1}^d (1-x_i^2)\big) - 1
\end{equation}
and the corresponding non-separable source term is
\begin{equation}
f(\bm{x})
= \exp\!\Big(\prod_{i=1}^d (1-x_i^2)\Big)
\sum_{k=1}^d
\Big[
-4x_k^2
\prod_{\substack{i=1,i\ne k}}^d (1-x_i^2)^2
+
2
\prod_{\substack{i=1,i\ne k}}^d (1-x_i^2)
\Big].
\label{eq:5:non-sep-source}
\end{equation}

\paragraph{TT-cross preprocessing and rank selection}
Each $(-1,1)$ is divided into $10$ subintervals (default $16$
Gauss--Legendre nodes per subinterval).
We compress~$f$ on the tensor-product Gauss grid by TT-cross with
prescribed stopping tolerance~$10^{-14}$; the resulting TT representation~$\widehat f$
has maximum bond rank $r_f = 17$ uniformly for $d=5,10,20$. For TT-TNN, we use
$\mathbf{r}=(1,17,\ldots,17,1)$ ($m=17$) and Adam learning rate $10^{-3}$.

\paragraph{Results}
Table~\ref{tab:5:non-sep} reports the data-approximation and
PDE-solution errors for CP-TNN and TT-TNN.

\begin{table}[htbp]
\centering
\caption{Comparison of CP-TNN and TT-TNN on the non-separable Poisson
problem~\eqref{eq:5:non-sep}. The data errors refer to different
quantities. CP-TNN trains an auxiliary
network at rank $p_{\rm CP}=100$ with $640{,}000$ optimizer steps for each $d$
to interpolate the non-separable factor~$g=u+1$~\cite[Table~1]{li2024tensor}.
TT-cross compresses the full source $f$ using a prescribed stopping
tolerance of $10^{-14}$, yielding a maximum bond rank of $17$
for $d=5,10,20$.  CP-TNN PDE
errors are taken from~\cite[Table~2]{li2024tensor}.}
\label{tab:5:non-sep}
\renewcommand{\arraystretch}{1.15}
\small
\setlength{\tabcolsep}{4.5pt}
\begin{tabular}{ccccccc}
\toprule
& \multicolumn{2}{c}{CP-TNN}
& & \multicolumn{3}{c}{TT-TNN } \\
\cmidrule(lr){2-3}\cmidrule(lr){5-7}
$d$
& data err.\ ($\ell^2$ on $g$) & $\ell^2$ rel.\ err.\ on $u$
&
& data err.\ (on $f$) & $e_{L^2}$ & $e_{H^1}$ \\
\midrule
$5$
& $1.24\times 10^{-6}$ & $6.86\times 10^{-7}$
&
& $2.87\times 10^{-15}$ & $3.82\times 10^{-7}$ & $1.09\times 10^{-6}$ \\
$10$
& $8.39\times 10^{-7}$ & $2.30\times 10^{-6}$
&
& $5.29\times 10^{-15}$ & $1.56\times 10^{-7}$ & $2.64\times 10^{-6}$ \\
$20$
& $2.18\times 10^{-7}$ & $2.94\times 10^{-5}$
&
& $1.63\times 10^{-14}$ & $1.55\times 10^{-6}$ & $7.66\times 10^{-6}$ \\
\bottomrule
\end{tabular}
\end{table}

For $d=5,10,20$, TT-cross yields data errors from
$2.87\times10^{-15}$ to $1.63\times10^{-14}$ at maximum bond
rank $17$. The corresponding TT-TNN solution errors are reported
in Table~\ref{tab:5:non-sep}.

\subsection{High-frequency solutions}
\label{sec:5:neumann-highfreq}

We consider a non-homogeneous Neumann problem with
a highly oscillatory exact solution. In the test problem
of~\cite[Section~5.4]{MR4817725}, we replace the fixed frequency~$\pi$
by a wave number~$k>0$.
\begin{equation}\label{eq:5:neumann}
\begin{cases}
-\Delta u + k^{2}\, u
    \;=\; 2k^{2}\,\displaystyle\sum_{i=1}^{d}\sin(k\,x_i),
& \bm{x}\in (0,1)^{d},\\
\dfrac{\partial u}{\partial \bm{n}} \;=\; -k,
& \bm{x}\in \Gamma_{i,\alpha},\ i=1,\ldots,d,\\[2mm]
\dfrac{\partial u}{\partial \bm{n}} \;=\; k\cos(k),
& \bm{x}\in \Gamma_{i,\beta},\ i=1,\ldots,d,
\end{cases}
\end{equation}
with the exact solution  $u(\bm{x}) \;=\; \sum_{i=1}^{d} \sin(k\,x_i).$
This problem corresponds to the Neumann loss
\eqref{eq:boundN} with $c=k^2$.

\paragraph{Discretization and training}
Each $(0,1)$ is divided into $100$ subintervals (default $16$
Gauss--Legendre nodes per subinterval).
 At the highest tested frequency $k=100\pi$, the solution contains $50$ wavelengths in each direction,
so each subinterval coincides with one half-wavelength resolved by
$16$ Gauss points.
The TT-rank vector
is fixed at $\mathbf{r}=(1,5,\ldots,5,1)$ for all reported $(d,k)$,
so $m = 5$ and $C\in\R^{5\times 5}$, irrespective of the wave
number.  The Adam learning rate is $5\times 10^{-3}$.

\paragraph{Comparison with CP-TNN at $k=\pi$}
At the lowest tested frequency $k=\pi$,
problem~\eqref{eq:5:neumann} reduces to the test
of~\cite[Section~5.4]{MR4817725}. For Table~\ref{tab:5:neumann-cp-comparison},
we rescale the CP-TNN errors in~\cite[Table~4]{MR4817725}, originally
normalized by $\|f\|_{L^2}$, by the factors $\|f\|_{L^2}/\|u\|_{L^2}$
and $\|f\|_{L^2}/|u|_{H^1}$, respectively. TT-TNN reduces the
relative $L^{2}$ error by an order of magnitude in $d=5$ and by a
factor of approximately $60$ in $d=10$, with comparable
improvements in the $H^{1}$-seminorm.

\begin{table}[htbp]
\centering
\caption{Comparison of CP-TNN and TT-TNN for problem
\eqref{eq:5:neumann} at $k=\pi$.}
\label{tab:5:neumann-cp-comparison}
\renewcommand{\arraystretch}{1.15}
\begin{tabular}{ccccc}
\toprule
& \multicolumn{2}{c}{CP-TNN}
& \multicolumn{2}{c}{TT-TNN}\\
\cmidrule(lr){2-3}\cmidrule(lr){4-5}
$d$
& $e_{L^2}$ & $e_{H^1}$
& $e_{L^2}$ & $e_{H^1}$\\
\midrule
$5$
& $3.76\times 10^{-6}$ & $3.10\times 10^{-5}$
& $2.65\times 10^{-7}$ & $2.72\times 10^{-6}$\\
$10$
& $7.02\times 10^{-6}$ & $6.99\times 10^{-5}$
& $1.09\times 10^{-7}$ & $1.70\times 10^{-6}$\\
\bottomrule
\end{tabular}
\end{table}

 \begin{table}[htbp]
\centering
\caption{Relative
errors for problem~\eqref{eq:5:neumann} at
$d\in\{5,10\}$ and wave numbers $k = j\pi$,
$j\in\{1,5,10,20,40,100\}$.  TT-TNN uses fixed $m = 5$ and $1600$
Gauss--Legendre points per direction at all reported $(d,k)$.}
\label{tab:5:neumann-highfreq}
\renewcommand{\arraystretch}{1.10}
\setlength{\tabcolsep}{6pt}
\begin{tabular}{ccccc}
\toprule
& \multicolumn{2}{c}{$d=5$}
& \multicolumn{2}{c}{$d=10$}\\
\cmidrule(lr){2-3}\cmidrule(lr){4-5}
$k/\pi$
& $e_{L^2}$ & $e_{H^1}$
& $e_{L^2}$ & $e_{H^1}$\\
\midrule
$1$   & $2.65\times 10^{-7}$ & $2.72\times 10^{-6}$
      & $1.09\times 10^{-7}$ & $1.70\times 10^{-6}$\\
$5$   & $2.75\times 10^{-7}$ & $1.14\times 10^{-6}$
      & $2.24\times 10^{-7}$ & $8.45\times 10^{-7}$\\
$10$  & $3.65\times 10^{-7}$ & $1.26\times 10^{-6}$
      & $6.01\times 10^{-7}$ & $1.77\times 10^{-6}$\\
$20$  & $1.28\times 10^{-6}$ & $2.70\times 10^{-6}$
      & $2.34\times 10^{-6}$ & $5.30\times 10^{-6}$\\
$40$  & $3.66\times 10^{-6}$ & $6.84\times 10^{-6}$
      & $6.91\times 10^{-6}$ & $1.44\times 10^{-5}$\\
$100$ & $1.46\times 10^{-5}$ & $2.62\times 10^{-5}$
      & $2.45\times 10^{-5}$ & $3.78\times 10^{-5}$\\
\bottomrule
\end{tabular}
\end{table}

\paragraph{Robustness in the wave number}
As shown in Table~\ref{tab:5:neumann-highfreq}, from $k=\pi$ to $k=100\pi$ the relative $L^{2}$ error
grows by roughly two orders of magnitude and the $H^{1}$-seminorm error
by roughly one.

\subsection{Variable-coefficient and non-separable problem}
\label{sec:5:variable}

We now extend the preceding source-side TT-cross treatment to a problem
in which both the diffusion coefficient and the source term require TT
compression. Specifically, find $u$ such that
\begin{equation}\label{eq:5:variable}
  -\nabla\!\cdot\!\bigl(a(\bm{x})\nabla u(\bm{x})\bigr)=f(\bm{x})
  \quad\text{in }\Omega=(0,1)^d,\quad
  u=0\quad\text{on }\partial\Omega,
\end{equation}
with the solution
$
u(\bm{x})
= \prod_{k=1}^d \sin(\pi x_k) \cdot
  \big(2 + \cos(\sum_{k=1}^d x_k)\big)
$
and the non-separable variable coefficient
$
a(\bm{x}) = 2 + \sin(\sum_{k=1}^d x_k) \in [1,3].
$
Here $\partial_{x_i}a=\cos(\sum_{k=1}^d x_k)$ for all $i$.
The corresponding Dirichlet loss is~\eqref{eq:boundD}, with $c=0$
and $A=aI$; the constant weight $w=C_F/\sqrt{\alpha_0}$ is omitted
in training.
\paragraph{TT-cross compression of the PDE data}
Both the coefficient $a(\bm{x})$ and the source term $f(\bm{x})$ are
compressed on the tensor-product Gauss grid by the TT-cross algorithm
of Section~\ref{sec:4:ttcross} with prescribed stopping tolerance~$10^{-14}$.
Table~\ref{tab:5:variable-ttcross} reports the resulting maximum TT ranks
and the discrete validation errors
\begin{equation}\label{eq:5:variable-eval}
e_{\rm val}(g)
:=
\Bigg(
\frac{\sum_{j=1}^{N_{\rm val}} \bigl|g(\bm{x}^{(j)}) - \widehat g(\bm{x}^{(j)})\bigr|^2}
     {\sum_{j=1}^{N_{\rm val}} \bigl|g(\bm{x}^{(j)})\bigr|^2}
\Bigg)^{1/2},
\quad N_{\rm val} = 10^4,
\end{equation}
where $\{\bm{x}^{(j)}\}_{j=1}^{N_{\rm val}}$ are independent uniformly
sampled nodes of the tensor-product Gauss--Legendre grid. TT-cross
achieves validation errors close to machine precision for both quantities.

\begin{table}[htbp]
\centering
\caption{TT-cross compression of the variable coefficient $a(\bm{x})$
and source term $f(\bm{x})$ for problem~\eqref{eq:5:variable}, at
prescribed stopping tolerance~$10^{-14}$. The errors are the discrete
relative~$\ell^2$ validation errors~\eqref{eq:5:variable-eval} evaluated
on $10^4$ independent uniformly sampled nodes of the tensor-product
Gauss--Legendre grid.}
\label{tab:5:variable-ttcross}
\renewcommand{\arraystretch}{1.15}
\begin{tabular}{ccccc}
\toprule
$d$  & $\operatorname{rank}(a)$ & $\operatorname{rank}(f)$
     & $e_{\rm val}(a)$ & $e_{\rm val}(f)$ \\
\midrule
$5$  & $3$ & $10$ & $1.86\times 10^{-15}$ & $1.99\times 10^{-15}$ \\
$10$ & $3$ & $10$ & $2.61\times 10^{-15}$ & $1.59\times 10^{-15}$ \\
$20$ & $3$ & $10$ & $4.80\times 10^{-15}$ & $3.42\times 10^{-15}$ \\
\bottomrule
\end{tabular}
\end{table}

\paragraph{Discretization and training}
Each 1-D interval is divided into $10$ subintervals (default
$16$ Gauss--Legendre nodes per subinterval). We take $m=7$,
slightly smaller than the source-term TT-rank $r_f = 10$ of
Table~\ref{tab:5:variable-ttcross}. Table~\ref{tab:5:variable-results}
reports the relative solution errors.

\begin{table}[htbp]
\centering
\caption{Relative errors of TT-TNN for the variable-coefficient
problem~\eqref{eq:5:variable}, using $\mathbf{r} = (1, 7, \ldots, 7, 1)$
and Adam learning rate $10^{-3}$.}
\label{tab:5:variable-results}
\renewcommand{\arraystretch}{1.15}
\begin{tabular}{ccc}
\toprule
$d$  & $e_{L^2}$ & $e_{H^1}$ \\
\midrule
$5$  & $5.19\times 10^{-8}$ & $1.78\times 10^{-7}$ \\
$10$ & $2.51\times 10^{-7}$  & $6.64\times 10^{-7}$ \\
$20$ & $2.64\times 10^{-6}$  & $5.36\times 10^{-6}$ \\
\bottomrule
\end{tabular}
\end{table}

\subsection{Eigenvalue problem}
\label{sec:5:laplace-eig}

Finally, we consider the eigenvalue problem:
find
$(\lambda, u) \in \mathbb R \times H_0^1(\Omega)$ with
$\|u\|_{L^2(\Omega)} = 1$ such that
\begin{equation}\label{eq:5:laplace-eig}
  -\Delta u=\lambda u\quad\text{in }\Omega=(0,1)^d,\quad
  u=0\quad\text{on }\partial\Omega.
\end{equation}
The smallest exact eigenpair, with unit $L^2$ normalization, is
$\lambda_{\text{exact}}=d\pi^2$ and
$u_{\text{exact}}(\bm x)=2^{d/2}\prod_{k=1}^d\sin(\pi x_k)$.
The corresponding eigenvalue loss is~\eqref{eq:boundEig}; for $c=0$,
it is $\|R(\Phi;\lambda_p\Phi)\|_0$ up to the constant factor
$C_F/\sqrt{\alpha_0}$, which is omitted as described in
Section~\ref{sec:loss-summary}.
Following Section~\ref{sec:4:alternating}, each outer iteration
computes a normalized Ritz pair and then takes exactly one network
update with both $C$ and $\lambda_p$ fixed.

Following~\cite[Section~5]{MR4817725}, for the computed eigenvalue
$\lambda^*$ we report the relative error
$e_\lambda := |\lambda^*-\lambda_{\text{exact}}|/|\lambda_{\text{exact}}|$
together with the projection-based relative eigenfunction errors $e_{L^2}$
and $e_{H^1}$. These use the projections of $u_{\rm exact}$ onto
$\operatorname{span}\{\Phi^*\}$ in the $L^2$ and gradient inner products,
respectively.

Table~\ref{tab:5:laplace-eig} compares the
errors of TT-TNN with the CP-TNN results
of~\cite[Table~5]{MR4817725}. Both methods reach
$e_{\lambda} \sim 10^{-14}$ for $d=5,10,20$. With $m^{2} = 25$ Galerkin
coefficients, half as many as CP-TNN, TT-TNN attains
comparable or better eigenfunction accuracy across all tested
dimensions, with $e_{L^2}$ between $2.98\times10^{-8}$ and $4.47\times10^{-8}$.
We report only the smallest eigenpair of the constant-coefficient
Laplacian here; the extension to variable coefficients and to multiple
eigenpairs (cf.~\cite{MR4721564}) is left to future work.

\begin{table}[H]
\centering
\caption{Comparison of CP-TNN~\cite[Table~5]{MR4817725} and TT-TNN for
the eigenvalue problem~\eqref{eq:5:laplace-eig}. Each $(0,1)$ is divided
into $100$ subintervals (default $16$ Gauss--Legendre nodes per
subinterval). The Adam learning rate is $3\times 10^{-3}$. CP-TNN uses
rank $p_{\mathrm{CP}} = 50$, while TT-TNN uses
$\mathbf r = (1,5,\ldots,5,1)$, so that $m^{2} = 25$.}
\label{tab:5:laplace-eig}
\renewcommand{\arraystretch}{1.15}
\small
\setlength{\tabcolsep}{4.5pt}
\begin{tabular}{ccccccc}
\toprule
& \multicolumn{3}{c}{CP-TNN}
& \multicolumn{3}{c}{TT-TNN} \\
\cmidrule(lr){2-4} \cmidrule(lr){5-7}
$d$
& $e_{\lambda}$ & $e_{L^2}$ & $e_{H^1}$
& $e_{\lambda}$ & $e_{L^2}$ & $e_{H^1}$ \\
\midrule
$5$
& $1.34\times 10^{-14}$ & $2.98\times 10^{-8}$ & $1.22\times 10^{-7}$
& $1.15\times 10^{-14}$ & $2.98\times 10^{-8}$ & $1.12\times 10^{-7}$ \\
$10$
& $1.66\times 10^{-14}$ & $9.54\times 10^{-8}$ & $1.59\times 10^{-7}$
& $2.91\times 10^{-14}$ & $4.47\times 10^{-8}$ & $1.75\times 10^{-7}$ \\
$20$
& $3.74\times 10^{-14}$ & $1.63\times 10^{-7}$ & $2.51\times 10^{-7}$
& $1.18\times 10^{-14}$ & $4.22\times 10^{-8}$ & $1.15\times 10^{-7}$ \\
\bottomrule
\end{tabular}
\end{table}

\section{Conclusion}\label{sec:conclusion}

We have presented a tensor-train tensor neural network (TT-TNN) Galerkin
method for high-dimensional second-order elliptic boundary-value and
eigenvalue problems.  Inserting a small linear coefficient matrix $C$
between neural TT half-chains forms a low-dimensional trial subspace, so
that $C$ is determined by Galerkin projection while the network parameters
$\theta$ are updated via residual losses.  The resulting Kronecker-product
Gram structure enables inexpensive half-chain POD stabilization, and
TT-cross approximation handles variable coefficients and non-separable data
without auxiliary network training. Numerical experiments in up to
$20$ dimensions demonstrate the accuracy of the method, including
for highly oscillatory solutions.

Future work will extend this framework beyond elliptic problems on
tensor-product domains.  Natural directions include space-time TT
formulations for parabolic, Schr\"odinger, and Fokker--Planck equations,
together with domain-embedding or coordinate-mapping techniques for general
geometries.

\appendix

\section{Proof of the qualitative \texorpdfstring{$\bm{H^m}$}{H\textasciicircum m}-density theorem}
\label{app:Hm-proof}

This section gives the full proof of \cref{thm:Hm-approx}.

For a matrix-valued function
$W:\Omega_k\to\mathbb R^{p\times q}$, we use the entrywise
Frobenius-type Sobolev norm
\begin{equation}\label{eq:entrywise-Hm}
  \|W\|_{H^m(\Omega_k;F)}^2
  \;:=\;
  \sum_{a=1}^{p}\sum_{b=1}^{q}
  \|W_{ab}\|_{H^m(\Omega_k)}^2.
\end{equation}

\begin{lemma}[Separated matrix-product estimate]
\label{lem:separated-product}
Let $r_0=r_d=1$ and
\[
  M^{(k)}\in
  C^m\!\bigl(\overline{\Omega}_k;
  \mathbb R^{r_{k-1}\times r_k}\bigr),
  \quad k=1,\ldots,d.
\]
Then the scalar-valued function
$v(\bm x):=M^{(1)}(x_1)\cdots M^{(d)}(x_d)$ satisfies
\begin{equation}\label{eq:product-estimate}
  \|v\|_{H^m(\Omega)}
  \;\leq\;
  \prod_{k=1}^{d}\|M^{(k)}\|_{H^m(\Omega_k;F)}.
\end{equation}
\end{lemma}

\begin{proof}
For every multi-index
$\alpha=(\alpha_1,\ldots,\alpha_d)$ with $|\alpha|\leq m$,
separation of the variables gives
\[
  D^\alpha v
  =
  \bigl(\partial_{x_1}^{\alpha_1}M^{(1)}\bigr)
  \cdots
  \bigl(\partial_{x_d}^{\alpha_d}M^{(d)}\bigr).
\]
The product is scalar because $r_0=r_d=1$. Repeated use of
$\|AB\|_F\leq\|A\|_F\|B\|_F$ therefore yields
\[
  |D^\alpha v(\bm x)|
  \leq
  \prod_{k=1}^{d}
  \bigl\|\partial_{x_k}^{\alpha_k}M^{(k)}(x_k)\bigr\|_F.
\]
After squaring, integrating, and applying Fubini's theorem,
\[
  \|D^\alpha v\|_{L^2(\Omega)}^2
  \leq
  \prod_{k=1}^{d}
  \bigl\|\partial_{x_k}^{\alpha_k}M^{(k)}
  \bigr\|_{L^2(\Omega_k;F)}^2.
\]
Summing over $|\alpha|\leq m$ and enlarging that index set to
$\{0,\ldots,m\}^d$ gives
\[
  \|v\|_{H^m(\Omega)}^2
  \leq
  \prod_{k=1}^{d}
  \sum_{j=0}^{m}
  \bigl\|\partial_{x_k}^{j}M^{(k)}
  \bigr\|_{L^2(\Omega_k;F)}^2,
\]
which is the square of~\eqref{eq:product-estimate}.
\end{proof}

\begin{proof}[Proof of \cref{thm:Hm-approx}]
Let $u\in H^m(\Omega)$ and $\varepsilon>0$. We proceed in four steps.

\medskip
\emph{Step 1: Polynomial approximation in $H^m(\Omega)$.}\;
Set
\[
  N_{d,m}
  :=\#\{\alpha\in\mathbb N_0^d:|\alpha|\leq m\},
  \quad
  C_{\Omega,m}
  :=|\Omega|^{1/2}N_{d,m}^{1/2}.
\]
Since the rectangular domain $\Omega$ satisfies the segment condition,
\cite[Theorem~3.22]{AdamsFournier2003} gives
$v\in C_c^\infty(\mathbb R^d)$ such that
\[
  \|u-v\|_{H^m(\Omega)}<\frac{\varepsilon}{4}.
\]
Applying the simultaneous polynomial approximation theorem
\cite[Theorem~1]{zbMATH01885736} on a compact box containing
$\overline\Omega\cup\operatorname{supp}v$, we obtain
$P\in\mathbb R[x_1,\ldots,x_d]$ satisfying
\[
  \max_{|\alpha|\leq m}
  \|D^\alpha(v-P)\|_{L^\infty(\Omega)}
  <\frac{\varepsilon}{4C_{\Omega,m}}.
\]
Consequently,
\[
  \|v-P\|_{H^m(\Omega)}
  \leq
  C_{\Omega,m}
  \max_{|\alpha|\leq m}
  \|D^\alpha(v-P)\|_{L^\infty(\Omega)}
  <\frac{\varepsilon}{4},
\]
and hence
\begin{equation}\label{eq:u-P}
  \|u-P\|_{H^m(\Omega)}<\frac{\varepsilon}{2}.
\end{equation}

\medskip
\emph{Step 2: Exact, untruncated TT representation of $P$.}\;
If $P\not\equiv0$, let $n_k:=\deg_{x_k}P$; if $P\equiv0$, set
$n_k:=0$. In either case set $N_k:=n_k+1$ and define
\[
  \phi_{i_k}^{(k)}(x_k):=x_k^{\,i_k-1},
  \quad i_k=1,\ldots,N_k.
\]
After inserting zero coefficients for absent monomials (all
coefficients being zero when $P\equiv0$),
\begin{equation}\label{eq:P-separable}
  P(\bm x)
  =
  \sum_{i_1=1}^{N_1}\cdots\sum_{i_d=1}^{N_d}
  a_{i_1\cdots i_d}
  \phi_{i_1}^{(1)}(x_1)\cdots\phi_{i_d}^{(d)}(x_d).
\end{equation}
Let
$\mathcal A=(a_{i_1\cdots i_d})
\in\mathbb R^{N_1\times\cdots\times N_d}$. If $P\not\equiv0$, for
$k=1,\ldots,d-1$ let
\[
  \mathcal A^{\langle k\rangle}
  \in
  \mathbb R^{(N_1\cdots N_k)\times(N_{k+1}\cdots N_d)}
\]
be its $k$th unfolding. Choose the minimal TT ranks
\[
  r_0=r_d=1,
  \quad
  r_k:=\operatorname{rank}\mathcal A^{\langle k\rangle},
  \quad
  1\leq r_k\leq
  \min\!\left\{\prod_{j=1}^{k}N_j,
  \prod_{j=k+1}^{d}N_j\right\}.
\]
The exact, untruncated TT factorization
\cite{oseledets2011tensor} then gives slices
\[
  \mathcal A^{(k)}(i_k)
  \in\mathbb R^{r_{k-1}\times r_k}
\]
such that
$a_{i_1\cdots i_d}
=\mathcal A^{(1)}(i_1)\cdots\mathcal A^{(d)}(i_d)$.
If $P\equiv0$, instead take $r_k=1$ for every $k$, set one scalar
core slice to zero, and set all
remaining scalar cores to one. This represents the zero tensor
exactly with all bond dimensions equal to one.

In either case define the lifted cores
\begin{equation}\label{eq:U-lift}
  U^{(k)}(x_k)
  :=
  \sum_{i_k=1}^{N_k}
  \mathcal A^{(k)}(i_k)\phi_{i_k}^{(k)}(x_k)
  \in
  C^\infty\!\bigl(\overline{\Omega_k};
  \mathbb R^{r_{k-1}\times r_k}\bigr).
\end{equation}
Substitution into~\eqref{eq:P-separable} and rearrangement of the
finite sums yield
\begin{equation}\label{eq:P-FTT}
  P(\bm x)
  =
  U^{(1)}(x_1)\cdots U^{(i_{\rm c})}(x_{i_{\rm c}})\,C\,
  U^{(i_{\rm c}+1)}(x_{i_{\rm c}+1})\cdots U^{(d)}(x_d),
\end{equation}
where we choose $C=I_{r_{i_{\rm c}}}$. This choice suffices for the
existence claim and is kept fixed in the neural approximation below.
This decomposition is full and untruncated. Its ranks are finite but
may be large; the argument supplies no low-rank or
dimension-independent complexity bound.

\medskip
\emph{Step 3: Entrywise neural approximation of the lifted cores.}\;
Fix $\delta>0$, to be chosen in Step~4. For each $k$, choose
\[
  0<\eta_k<
  \frac{\delta}
  {\bigl(|\Omega_k|(m+1)r_{k-1}r_k\bigr)^{1/2}}.
\]
Each scalar entry $U_{ab}^{(k)}$ belongs to
$C^m(\overline{\Omega_k})$. Hornik's scalar-output derivative
approximation theorem
\cite[Theorem~3]{HORNIK1991251} therefore gives a finite-width,
one-hidden-layer scalar network $g_{ab}^{(k)}$ with activation
$\sigma$ such that
\begin{equation}\label{eq:Cm-approx}
  \max_{\substack{1\leq a\leq r_{k-1}\\1\leq b\leq r_k}}
  \max_{0\leq j\leq m}
  \sup_{x_k\in\overline{\Omega_k}}
  \left|
  \partial_{x_k}^{j}
  \bigl(U_{ab}^{(k)}-g_{ab}^{(k)}\bigr)(x_k)
  \right|
  <\eta_k.
\end{equation}
Because there are only finitely many entries, their hidden units can
be concatenated and their linear output weights grouped into one
finite-width vector-output network
$\widetilde G^{(k)}:\Omega_k\to
\mathbb R^{r_{k-1}r_k}$. Reshaping its output entrywise gives
$G^{(k)}:\Omega_k\to
\mathbb R^{r_{k-1}\times r_k}$.

For any $f\in
C^m(\overline{\Omega_k};\mathbb R^N)$, with the $C^m$ norm taken as
the maximum over components and derivatives,
\begin{equation}\label{eq:Cm-to-Hm}
  \|f\|_{H^m(\Omega_k;\mathbb R^N)}^2
  =
  \sum_{j=0}^{m}\|f^{(j)}\|_{L^2(\Omega_k;\mathbb R^N)}^2
  \leq
  |\Omega_k|(m+1)N
  \|f\|_{C^m(\overline{\Omega_k};\mathbb R^N)}^2.
\end{equation}
Applying~\eqref{eq:Cm-to-Hm} with
$N=r_{k-1}r_k$ and using~\eqref{eq:Cm-approx} gives
\begin{equation}\label{eq:Uk-Gk}
  \|U^{(k)}-G^{(k)}\|_{H^m(\Omega_k;F)}
  <\delta,
  \quad k=1,\ldots,d.
\end{equation}
This construction proves density in the union over all finite
TT ranks and network widths. It does not assert density of the fixed
three-hidden-layer, width-$100$ architecture used in the numerical
experiments.

\medskip
\emph{Step 4: Product error and conclusion.}\;
With $C=I_{r_{i_{\rm c}}}$ as in Step~2, define
\[
  \Phi(\bm x;\theta,C)
  :=
  G^{(1)}(x_1)\cdots G^{(i_{\rm c})}(x_{i_{\rm c}})\,C\,
  G^{(i_{\rm c}+1)}(x_{i_{\rm c}+1})\cdots G^{(d)}(x_d).
\]
Set $M:=\max_{1\leq k\leq d}\|U^{(k)}\|_{H^m(\Omega_k;F)}$.
Since inserting $C=I_{r_{i_{\rm c}}}$ leaves both products unchanged,
the telescoping identity, with $\Phi=\Phi(\cdot;\theta,C)$,
\begin{equation}\label{eq:telescoping}
  P-\Phi
  =
  \sum_{k=1}^{d}
  U^{(1)}\cdots U^{(k-1)}
  \bigl(U^{(k)}-G^{(k)}\bigr)
  G^{(k+1)}\cdots G^{(d)}
\end{equation}
and \cref{lem:separated-product} imply
\[
  \|P-\Phi\|_{H^m(\Omega)}
  \leq
  d(M+\delta)^{d-1}\delta,
\]
since
$\|G^{(k)}\|_{H^m(\Omega_k;F)}\leq M+\delta$.
Choose $0<\delta\leq1$ so that
$d(M+1)^{d-1}\delta<\varepsilon/2$. Then
\begin{equation}\label{eq:P-Phi}
  \|P-\Phi\|_{H^m(\Omega)}<\frac{\varepsilon}{2}.
\end{equation}
Combining~\eqref{eq:u-P} and~\eqref{eq:P-Phi} gives
\[
  \|u-\Phi(\cdot;\theta,C)\|_{H^m(\Omega)}
  \leq
  \|u-P\|_{H^m(\Omega)}
  +\|P-\Phi\|_{H^m(\Omega)}
  <\varepsilon,
\]
which proves the theorem for the TT-TNN representation with explicit $C$.
\end{proof}

\bibliographystyle{siam}
\bibliography{references}

\end{document}